\documentclass[a4paper,11pt,reqno,oneside]{amsart}

\usepackage[T1]{fontenc}
\usepackage{lmodern,amssymb,mathtools,booktabs}
\usepackage[expansion=false]{microtype}
\usepackage[width=157mm,top=27mm,bottom=27mm,headheight=14pt,headsep=8mm,footskip=10mm]{geometry}
\usepackage[colorlinks=true,linkcolor=blue,citecolor=blue,urlcolor=blue]{hyperref}
\usepackage{etoolbox}

\makeatletter
\patchcmd{\@setaddresses}{\indent}{\noindent}{}{}
\patchcmd{\@setaddresses}{\indent}{\noindent}{}{}
\patchcmd{\@setaddresses}{\indent}{\noindent}{}{}
\patchcmd{\@setaddresses}{\indent}{\noindent}{}{}
\makeatother

\hypersetup{pdftitle={Volume and phase of cable knots near a root of unity},pdfauthor={Vishnu Jejjala}}

\numberwithin{equation}{section}
\newtheorem{theorem}{Theorem}[section]
\newtheorem{proposition}[theorem]{Proposition}
\newtheorem{lemma}[theorem]{Lemma}
\newtheorem{corollary}[theorem]{Corollary}

\newcommand{\ii}{\mathrm i}
\newcommand{\e}{\mathrm e}
\newcommand{\dd}{\mathrm d}
\newcommand{\ZZ}{\mathbb Z}
\newcommand{\RR}{\mathbb R}
\newcommand{\QA}{\overline{\mathbb Q}}
\newcommand{\Vol}{\operatorname{Vol}}

\newcommand{\ph}{\operatorname{ph}}
\newcommand{\PV}{\operatorname{PV}}
\newcommand{\dist}{\operatorname{dist}}
\newcommand{\calI}{\mathcal I}
\newcommand{\calO}{\mathcal O}
\newcommand{\calV}{\mathcal V}
\newcommand{\err}{\varepsilon}
\newcommand{\av}{\operatorname{Av}}
\newcommand{\sint}{\sideset{}{'}\sum_a}
\newcommand{\sinc}{\operatorname{sinc}}

\allowdisplaybreaks[1]
\title{Volume and phase of cable knots near a root of unity}

\author{Vishnu Jejjala}

\address{Mandelstam Institute for Theoretical Physics, School of Physics,\newline
University of the \mbox{Witwatersrand}, \mbox{Johannesburg} 2050, South Africa\newline
National Institute for Theoretical and Computational Sciences, Gauteng, South Africa}

\email{\href{mailto:v.jejjala@wits.ac.za}{v.jejjala@wits.ac.za}}
\email{\href{mailto:vishnu.jejjala@gmail.com}{vishnu.jejjala@gmail.com}}


\begin{document}

\begin{abstract}
Let $J_n$ be the reduced colored Jones polynomial of the $(p,w)$-cable of a connected sum of $d$ figure-eight knots, with $w\ge2$ and $\gcd(p,w)=1$.
For $d\ge2$, these cables violate the volume conjecture at $q=\exp(2\pi\mathrm{i}/n)$.
The shift to $q_n=\exp(2\pi\mathrm{i}/(n+1-\lambda/(n+1)))$ restores the volume limit when $\lambda=1$.
We classify the phase of the ratio $Q_n=J_{n+1}(q_{n+1})/J_n(q_n)$ for every fixed real $\lambda\ne0$.
For $d\ge2$, $2\pi\arg Q_n$ converges modulo $\pi^2$ if and only if $w=2$ and $d$ is even.
Its limit is then $\pi^2/2$, although $|Q_n|$ has subsequences tending to zero and to infinity.
For $d=1$, the phase converges exactly when $w=2$ or when $w=3$ and $p$ is even, with limits $\pi^2/2$ and $-p\pi^2/3$, respectively.
The complex ratio converges precisely when $d=1$ and either $w=2$ or $w=3$ with $p\equiv2\pmod{4}$.
\end{abstract}

\maketitle
\renewcommand\baselinestretch{1.1}

\section{Introduction}\label{sec:intro}

Hang~\cite{hang2026cable} constructed an infinite family of counterexamples to the Murakami--Murakami volume conjecture~\cite{Murakami:1999hdz}.
At the phase proposed in~\cite{Hughes:2025cei}, the volume conjecture appears to survive.
For each of Hang's knots, the shifted evaluation recovers the volume along the full sequence of colors.
The ratio of consecutive values of the colored Jones polynomial still depends on the residue class of the color.
We determine when its phase converges and when the ratio itself converges.

Let $J_n(K;q)$ be the zero-framed, reduced colored Jones polynomial of a knot $K\subset S^3$ in the $n$-dimensional representation of $SU(2)$, normalized by $J_n(\bigcirc;q)=1$.
Write $\zeta_m=\e^{2\pi\ii/m}$ and $\calV_n(K;q)=(2\pi/n)\log|J_n(K;q)|$, with $\log0=-\infty$.
Murakami and Murakami~\cite{Murakami:1999hdz} identified Kashaev's invariant with $J_n(K;\zeta_n)$.
In these terms, Kashaev's conjecture~\cite{Kashaev:1996kc} asserts that $\calV_n(K;\zeta_n)\to\Vol(S^3\setminus K)$ for every hyperbolic knot $K$, with sectional curvature normalized to $-1$.
Murakami and Murakami extended the conjecture to all knots by summing the volumes of the hyperbolic pieces in the Jaco--Shalen--Johannson (JSJ) decomposition of the exterior.
This sum is $v_3$ times the relative simplicial volume, where $v_3$ is the volume of a regular ideal tetrahedron~\cite{soma1981gromov,budney2006jsj}.

Under connected sum, the reduced colored Jones polynomial is multiplicative and the volume is additive.
Cabling preserves the volume because the cable space is Seifert fibered, but it replaces a single evaluation by a sum over colors of the companion.

Let $E=4_1$ be the figure-eight knot and $V=\Vol(S^3\setminus E)$.
For integers $p,w,d$, set
\begin{equation}
 L=L_{p,w,d}=C_{p,w}(E^{\#d})\,,
 \qquad p\in\ZZ\,,\quad w\ge2\,,\quad (p,w)=1\,,\quad d\ge1\,.
 \label{eq:family}
\end{equation}
The cable has slope $p\mu+w\ell_{\mathrm{pref}}$, where $\mu$ and $\ell_{\mathrm{pref}}$ are the positive meridian and preferred longitude of the companion.
The winding number is $w$ and the predicted volume is $dV$.
For $d\ge2$, these are Hang's counterexamples.
For example, $\calV_n(L_{1,2,2};\zeta_n)$ tends to $2V$ along the odd colors and has limit superior at most $V$ along the even colors.
Since these cables are satellites, Kashaev's conjecture for hyperbolic knots remains open.

\newpage
\subsection{The choice of phase}
Machine learning experiments showed that a single evaluation of the ordinary Jones polynomial at $\e^{3\pi\ii/4}$ could be used to estimate the volume of a hyperbolic knot~\cite{Craven:2020bdz}.
For the adjoint Jones polynomial, the corresponding phase is $\e^{8\pi\ii/15}$~\cite{Hughes:2025cei}.
These observations at $n=2$ and $n=3$ motivated the proposal to replace $\zeta_n$ in the volume conjecture by the interpolating sequence
\begin{equation}
 q_n=\exp\!\left(2\pi\ii\,\frac{n+1}{n(n+2)}\right)
 =\zeta_{n+1}\exp\!\left(\frac{2\pi\ii}{n(n+1)(n+2)}\right)\,.
 \label{eq:proposed}
\end{equation}
In the $SU(2)$ Chern--Simons parametrization $q=\exp(2\pi\ii/(k+2))$, this amounts to taking the fractional level $k=n-1-1/(n+1)$.

The two neighboring integer levels illustrate how sensitive the volume limit is to the choice of $q$.
At $k=n-2$, the figure-eight knot satisfies $\calV_n(E;\zeta_n)\to V$~\cite{murakami2011introduction}.
At $k=n-1$, we have $J_n(E;\zeta_{n+1})=1$ for every $n$.
In fact, $J_n(K;\zeta_{n+1})=1$ for every knot, since each nonconstant term of the cyclotomic expansion contains $q^n+q^{-n}-q-q^{-1}$~\cite{habiro2008unified,garoufalidis2011asymptotics}.
Thus for a knot of positive volume, the proposal requires an angular displacement of order $n^{-3}$ to take the polynomial from one to an exponentially large value.

For satellites we interpret the volume in the shifted conjecture as the same sum of hyperbolic volumes.
For $L_{1,2,2}$ the shift gives the limit $2V$ along both the even and the odd colors.
More generally, $\calV_n(L;q_n)\to dV$ for every cable in~\eqref{eq:family} by Theorem~\ref{thm:volume}.
Pratik Roy~\cite{roy2026proof} independently proved this limit for a more general class of evaluations.

The distinction between even and odd colors is still visible in the prefactor.
For $L_{1,2,2}$, the quotient $|J_n(L_{1,2,2};q_n)|/|J_n(E;q_n)|^2$ is asymptotic to $n$ for even $n$ and to $4-\pi$ for odd $n$ (Corollary~\ref{cor:parity}).
Both contributions disappear in the limit of the normalized logarithm.

\subsection{The phase and the complex ratio}
The ratio of consecutive values detects this parity dependence directly.
At the ordinary roots, such a ratio enters the complex volume conjecture.
For a hyperbolic knot, the proposal in~\cite{murakami2002kashaev} relates the ratio $J_{n+1}(K;\zeta_{n+1})/J_n(K;\zeta_n)$ to the Chern--Simons invariant of the complement.
The invariant modulo $\pi^2$ is conjectured to equal $2\pi$ times the imaginary part of a limiting logarithm of this ratio.
The principal argument of $J_n(K;\zeta_n)$ is bounded wherever it is defined, so dividing it by $n$ would lose all phase information.

We study the corresponding ratio at~\eqref{eq:proposed} and at nearby points.
To vary the angular displacement from $\zeta_{n+1}$ on the scale $n^{-3}$, we set
\begin{equation}
 M=n+1\,,\qquad h=M^{-1}\,,\qquad R=M-\lambda h\,,\qquad
 q_n(\lambda)=\e^{2\pi\ii/R}\,.
 \label{eq:scale}
\end{equation}
Here, $\lambda$ is a fixed nonzero real number and $q_n(1)=q_n$.
We take $n$ sufficiently large that $M>2w|\lambda|$, so $R>n$ and $0<|a\lambda h|<1/2$ for $1\le |a|\le w$.
For the cables~\eqref{eq:family}, put
\begin{equation}
 W_n=J_n(L;q_n(\lambda))\,,\qquad Q_n=\frac{W_{n+1}}{W_n}\,,\qquad
 \Theta_n=2\pi\arg Q_n\quad\text{in }\RR/\pi^2\ZZ\,.
 \label{eq:theta}
\end{equation}
The numerator is evaluated at $q_{n+1}(\lambda)$.
We use $\Theta_n$ only when both values are nonzero.
We take the phase class \emph{before} passing to the limit.
This removes the choice of branch and allows the phase to converge even when the logarithm of the ratio has no finite limit.

Consider the two cables $L_{1,2,2}$ and $L_{1,3,2}$ at $\lambda=1$.
Both have growth rate $2V$.
For the first, $\Theta_n\to\pi^2/2$.
For the second, two subsequences of odd starting colors give distinct limits, $\pi^2/3$ and $2\pi^2/3$.
Our first theorem determines exactly when the phase converges.

\begin{samepage}
\begin{theorem}[Phase classification]\label{thm:phase}
Fix $L$ as in~\eqref{eq:family} and $\lambda\in\RR\setminus\{0\}$.
The phase $\Theta_n$ is eventually defined and convergent if and only if one of the following conditions holds.
\begin{equation}
 \begin{array}{c@{\qquad}c@{\qquad}c}
 d & \textup{Conditions} & \textup{Limit modulo }\pi^2\\
 \midrule
 \textup{even} & w=2 & \pi^2/2\\[2pt]
 1 & w=2 & \pi^2/2\\[2pt]
 1 & w=3\,,\quad p\ \textup{even} & -p\pi^2/3
 \end{array}
 \label{eq:classification}
\end{equation}
In every other case there are at least two distinct subsequential limits on classes where $\Theta_n$ is eventually defined.
For $w=3$ and even $d$, in particular,
\begin{equation}
 \Theta_n\longrightarrow
 \begin{cases}
 p\pi^2/3 & n\equiv11\pmod{12}\,,\\
 -p\pi^2/3 & n\equiv3\pmod{12}
 \end{cases}
 \qquad\text{in }\RR/\pi^2\ZZ\,.
 \label{eq:phase}
\end{equation}
\end{theorem}
\end{samepage}

For $L_{1,2,2}$ at $\lambda=1$, the phase converges even though $|Q_n|$ tends to zero along the even colors and to infinity along the odd colors.
The second theorem determines when the full complex ratio converges.

\begin{theorem}[Complex ratio]\label{thm:ratio}
For $L$ and $\lambda$ as in Theorem~\ref{thm:phase}, the sequence $Q_n$ is eventually defined with a finite limit if and only if $d=1$ and either $w=2$ or $w=3$ with $p\equiv2\pmod4$.
In these cases
\begin{equation}
 Q_n\longrightarrow Q_\infty=
 \exp\!\left(\frac{V}{2\pi}-\frac{\ii\pi p}{2}\left(w+\frac1w\right)\right)\,.
 \label{eq:complexlimit}
\end{equation}
The error satisfies $|Q_n-Q_\infty|\asymp n^{-1/2}$.
For every $d\ge2$ the two indicated subsequences satisfy
\begin{equation}
 |Q_n|\asymp
 \begin{cases}
 n^{1-d} & n\equiv-2\pmod{4w}\,,\\
 n^{d-1} & n\equiv-1\pmod{4w}\,.
 \end{cases}
 \label{eq:modratio}
\end{equation}
\end{theorem}

For $d\ge2$,~\eqref{eq:modratio} precludes a finite limit of the logarithm on any branch.
The figure-eight factors are real on the unit circle.
The relative phases come from the cabling weights and, for the full ratio, the framing.
Taking the fourth power of the unit phase removes the limiting framing contribution.
We make no identification of the limits in~\eqref{eq:classification} with a Chern--Simons invariant of the satellite.

The classification depends on the evaluation.
For $w=2$ and odd $d\ge3$, changing the period to $n+3/10$ gives a limiting phase of $\pi^2/2$, whereas $n+1/4$ still gives no limit.
Theorem~\ref{thm:fixed} treats all fixed displacements in $(0,1)$ for these cables.

\subsection{Volume and earlier work}
For $d\ge2$, Hang~\cite{hang2026cable} proved that the unrestricted limit superior at $\zeta_n$ equals $dV$ and obtained
\begin{equation}
 \lim_{\substack{n\to\infty\\(n,2w)=1}}\calV_n(L;\zeta_n)=dV\,,
 \qquad
 \limsup_{\substack{n\to\infty\\(n,w)>1}}\calV_n(L;\zeta_n)\le V\,.
 \label{eq:hang}
\end{equation}
The quantum dimension $[n]_q$ vanishes at $q=\zeta_n$.
When $(n,w)>1$, no companion color is a multiple of $n$, and Hang differentiates the unreduced cabling formula to divide by the quantum dimension.
By the product rule, at most one of the $d$ factors can contribute exponential growth in Hang's estimate.
At the shifted evaluation~\eqref{eq:scale}, the dimension tends to one and all $d$ factors can contribute.
Our estimate holds along the full sequence of colors.

\begin{theorem}[Fixed-shift volume estimate]\label{thm:volume}
For every $L$ in~\eqref{eq:family} and every nonzero real algebraic $\lambda$,
\begin{equation}
 \calV_n(L;q_n(\lambda))=dV+O_{p,w,d,\lambda}\!\left(\frac{\log n}{n}\right)\,.
 \label{eq:main}
\end{equation}
The estimate holds for all nonzero real $\lambda$ if $d=1$, $d=3$, $d$ is even, or $w=2$.
\end{theorem}

\smallskip
\noindent\textit{Possible exceptions.}
For each fixed cable with odd $d\ge5$ and $w>2$, at most $2w-\varphi(2w)-1$ transcendental values of $\lambda$ remain undecided, where $\varphi$ is Euler's totient.
Such a value requires the constant in~\eqref{eq:oddconstant} to vanish on a residue class.
Section~\ref{sec:finite} rules this out for $w\le25$ and $d\in\{5,7,9\}$.
The obstruction to phase convergence uses only classes on which we prove nonvanishing for every nonzero real $\lambda$.
At~\eqref{eq:proposed} the ratios are eventually defined for every cable in~\eqref{eq:family}.

\smallskip
\noindent\textit{Relation to Roy's work.}
Roy's Theorem~1.1 in~\cite{roy2026proof} allows a period $n+x_n$ for which $(n+1)(1-x_n)$ tends to a nonzero real algebraic number, or to any nonzero real number for $d=1$, $d=3$, or even $d$.
For odd $d\ge5$, his proof also leaves at most finitely many possible exceptions.
In~\eqref{eq:scale} we fix $(n+1)(1-x_n)=\lambda$ for every $n$.
On the common range, the estimate~\eqref{eq:main} also follows from the logarithmic bound in Roy's proof of Theorem~1.1.

Several ingredients of Proposition~\ref{prop:residues} appear in~\cite{roy2026proof}.
Roy's Propositions~3.1 and~3.3 treat the dominant color and the two leading terms for one summand, respectively.
Both analyses use the omitted end term and a projection of the linear coefficient to control cancellation, as in his Propositions~4.2 and~4.5.
The winding-two asymptotics at $\lambda=1$ in Corollary~\ref{cor:parity} follow also from (44) of~\cite{roy2026proof}.

Roy estimates the overlap of sine products at the neighboring root and then controls the perturbation.
We localize the products directly at the displaced period.
Our phase problem requires a comparison of the complex coefficients at consecutive colors.
Lemmas~\ref{lem:sine} and~\ref{lem:U} give the sine bound and the nonvanishing of the quadratic sum used in Theorems~\ref{thm:phase} and~\ref{thm:ratio}.
Theorem~\ref{thm:fixed} treats a different scale, since $x_n=\delta\in(0,1)$ gives $(n+1)(1-x_n)\to\infty$.
Proposition~\ref{prop:two} gives the linear correction for two summands.

\smallskip
\noindent\textit{Nearby evaluations.}
The original motivation for~\eqref{eq:proposed} was to improve the estimate of the volume at finite color.
For $E$, the asymptotic at $\zeta_n$ goes back to Ekholm~\cite{murakami2011introduction}.
The expansion in~\cite{andersen2006asymptotics} and the calculation in Section~\ref{sec:local} give
\begin{align}
 \calV_n(E;\zeta_n)&=V+3\pi(\log n)/n+O(n^{-1})\,,\notag\\
 \calV_n(E;q_n(\lambda))&=V+\pi(\log n)/n+O_\lambda(n^{-1})\,.
 \label{eq:faster}
\end{align}
The improvement in the leading correction holds at every fixed nonzero $\lambda$.

Earlier work on the figure-eight knot considers $\exp(2\pi\ii r/n)$ for fixed real $r$ near one~\cite{murakami2004some,murakami2007colored}.
The full limit in~\cite{murakami2004some} holds for irrational $r$ in $(5/6,7/6)$ or $r=1$.
In~\eqref{eq:proposed}, $r=(n+1)/(n+2)$ is rational and varies with $n$.
For a fixed nonintegral displacement $a$ in the period $n+a$, the asymptotic formula for $E$ contains the factor $\sin(\pi a)/(\pi a)$~\cite{wong2022asymptotic}.
Here $a=1-\lambda/(n+1)$ approaches a zero of this factor.
We need an estimate that resolves this zero for several companion colors at once.
Related results include the analysis of figure-eight cables at the ordinary root and at real exponential arguments~\cite{murakami2002mahler,le2010volume,murakami2025colored}, half-integral periods for satellites~\cite{wong2019volume}, and competing maxima in figure-eight sums~\cite{kalfagianni2026asymptotics}.

Section~\ref{sec:phase} proves the two classification theorems from an asymptotic formula on each residue class.
Sections~\ref{sec:identity}--\ref{sec:lattice} derive that formula.
Section~\ref{sec:nonzero} treats the possibility of a vanishing leading coefficient and proves Theorem~\ref{thm:volume}.
Section~\ref{sec:fixed} compares the phase at a fixed displacement.
Section~\ref{sec:examples} gives explicit examples and finite-color tests.

\section{The phase on residue classes}\label{sec:phase}

The phase records information lost on taking the normalized logarithm of the absolute value.
We first separate the common exponential, the framing, and the dependence on the residue of $M$.
For $d\ge2$, three consecutive residues will suffice to obstruct convergence.
For $d=1$, we compare finite quadratic sums.

\subsection{The complex coefficients}
Put $H=2w$, $\beta=p/H$, $s=d-1$, and $z=\pi(-d\sqrt3+\ii\beta)$.
Define
\begin{align}
 S_0&=1\,,\qquad S_j=\prod_{v=1}^j 2\sin(\pi v/R)\,,\qquad
 T=T_M=\sum_{j=0}^{M-1} S_j^2\,,\label{eq:T}\\
 \Omega_M&=q_n(\lambda)^{-pw(n^2-1)/4-p/(4w)}\,,\label{eq:framing}\\
 B_M&=\e^{-\ii\pi\beta\lambda w^2h}\,
 \frac{R\sin(\pi n/R)}{\pi}\,
 \frac{\Omega_M^{-1}W_n}{(\lambda h)^d T^d}\,.
 \label{eq:normalize}
\end{align}
Fractional powers use $\log q_n(\lambda)=2\pi\ii/R$.
The factor $R\sin(\pi n/R)/\pi$ tends to one.
The small exponential in~\eqref{eq:normalize} removes the common phase of the two ends of the cabling sum.

For $1\le |a|\le w$ put
\begin{equation}
 r_a=1+(w-a)M\,,\qquad
 A_a=(-1)^{a+dr_a}a^d
 \exp\!\big(\ii\pi\beta(a^2M+2ar_a)\big)\,.
 \label{eq:weights}
\end{equation}
The class of $r_a$ modulo $H$ and the algebraic weight $A_a$ depend only on $M$ modulo $4w$.
In particular, $A_{-w}=(-1)^d A_w$.
A prime on a sum over $a$ means $0<|a|<w$.

For $k\ge1$ and $b\not\equiv0\pmod H$, set
\begin{align}
 L_k(b)&=\PV\sum_{r\equiv b\ (H)}r^{-k}
 =\frac{(-1)^{k-1}}{(k-1)!}
 \left(\frac{\dd}{\dd b}\right)^{k-1}\frac{\pi}{H}\cot\frac{\pi b}{H}
 \ \in\ \pi^k\QA\,,\label{eq:cot}\\
 D_k&=\sum_{\ell\ge1}\big[(H\ell-1)^{-k}-(H\ell+1)^{-k}\big]\,.
 \label{eq:D}
\end{align}
The partial fraction expansion of the cotangent gives~\eqref{eq:cot}, with $b$ viewed as real before evaluation at an integer.
Only $L_1$ requires the principal value.

\begin{proposition}[Asymptotics on a residue class]\label{prop:residues}
Fix $M$ modulo $4w$ and let $M\to\infty$ on this class.
Then
\begin{equation}
 T=3^{-1/4}M^{3/2}\e^{MV/(2\pi)}(1+O(M^{-1}))\,.
 \label{eq:Tgrowth}
\end{equation}
For a single figure-eight summand, $d=1$, we have
\begin{equation}
 B_M=\frac{1}{H\sqrt h}\sqrt{\frac{\pi}{-z}}\,U_M
       +\frac{2A_w}{H}+O(\sqrt h)\,,\qquad U_M=\sint A_a\ne0\,.
 \label{eq:single}
\end{equation}
Here and below the square root is principal.
For $d\ge2$ and $(M,H)=1$, there is a unique $a_*$ in the interior range satisfying $(a_*-w)M\equiv1\pmod H$, and
\begin{equation}
 B_M\sim\frac{A_{a_*}}{(a_*\lambda h)^s}\,,\qquad
 \frac{|W_n|}{T^d}\sim |a_*\lambda|h\,.
 \label{eq:unit}
\end{equation}
For $d\ge2$ and $(M,H)>1$, the limits are
\begin{align}
 B_M&\longrightarrow C=\sint A_aL_s(r_a)+A_w[L_s(1)-1]
       =\alpha\pi^s-A_w\,,\quad \alpha\in\QA
       &&(d\ \text{even})\,,\label{eq:even}\\
 B_M&\longrightarrow C_0=\sint A_aL_s(r_a)+A_wD_s
       &&(d\ \text{odd})\,.\label{eq:oddconstant}
\end{align}
In~\eqref{eq:even}, $C\ne0$.
\end{proposition}

We prove the asymptotic formulas in Sections~\ref{sec:identity}--\ref{sec:lattice} and the nonvanishing of $U_M$ in Lemma~\ref{lem:U}.
The term $-A_w$ in~\eqref{eq:even} comes from the omission of exactly one offset.
For odd $d\ge3$ we need the nonvanishing of~\eqref{eq:oddconstant} on just one class for the phase argument.
Section~\ref{sec:nonzero} treats the other classes for the volume estimate.

\subsection{A criterion for convergence}
For $u\ne0$ write $\ph(u)=u/|u|$.
Set $F_M=\ph(W_{M-1})^4$ whenever $W_{M-1}\ne0$.
Then
\begin{equation}
 \frac{F_{M+1}}{F_M}=\exp\!\left(\frac{2\ii}{\pi}\Theta_n\right)\,.
 \label{eq:branch}
\end{equation}
The map $\Theta\mapsto\exp(2\ii\Theta/\pi)$ identifies $\RR/\pi^2\ZZ$ with the unit circle.
The fourth power removes the limiting contribution of the framing, since
\begin{equation}
 \Omega_M=\exp\!\left(-\frac{\ii\pi pw}{2}(M-2)\right)(1+O(M^{-1}))\,.
 \label{eq:framephase}
\end{equation}
All real factors in~\eqref{eq:normalize} disappear on taking the fourth power of their unit phase.

Write $f_j$ for the limit of $F_M$ on $M\equiv j\pmod{4w}$ whenever a nonzero leading term for $B_M$ has been established there.
If all classes have such limits, convergence in~\eqref{eq:branch} is equivalent to $f_j=f_0 u^j$ for a single $u$ with $u^{4w}=1$.
Indeed, each consecutive quotient has a limit on each class, and there are only finitely many classes.
Even if only three consecutive limits are known, convergence requires
\begin{equation}
 f_j^2=f_{j-1}f_{j+1}\,.
 \label{eq:geometric}
\end{equation}
Failure of~\eqref{eq:geometric} exhibits two distinct subsequential limits.

\subsection{Two or more summands}
Assume $d\ge2$ and write $\xi=\e^{2\pi\ii p/w}$.
For $(j,H)=1$,~\eqref{eq:unit} gives
\begin{equation}
 f_j=\xi^{a_*^2j}\,,\qquad f_1=\xi\,,\qquad f_{-1}=\xi^{-1}\,.
 \label{eq:unitphase}
\end{equation}
Indeed, $r_{a_*}\equiv0\pmod H$ in~\eqref{eq:weights}, and $a_*=1-w,w-1$ for $j=1,-1$, respectively.

\begin{proof}[Proof of Theorem~\ref{thm:phase} for even $d$]
For $M\equiv0\pmod{4w}$ all offsets are congruent to one and the interior weights at opposite centers are complex conjugates.
The end weight $A_w$ is real.
Thus the nonzero limit~\eqref{eq:even} is real, and $f_0=1$.
By~\eqref{eq:geometric} with $j=1$, convergence would require $f_2=\xi^2$.

For $M\equiv2\pmod{4w}$ the end weight is again real.
Writing $C=\alpha\pi^s-A_w$ as in~\eqref{eq:even}, we have
\begin{equation}
 f_2=\ph(C)^4=(C/\overline C)^2\,.
\end{equation}
If $f_2$ is algebraic, then so is $\rho=C/\overline C$.
The identity $(\alpha-\rho\overline\alpha)\pi^s=(1-\rho)A_w$ then forces $\rho=1$ by transcendence of $\pi$.
Consequently, $f_2$ can equal the algebraic number $\xi^2$ only if $\xi^2=1$.
Since $\xi$ has order $w$, this excludes all $w\ge3$.

For $w=2$ and $M$ even the two interior centers have the same offset class and opposite weights because $p$ is odd.
Only the real end contribution remains in~\eqref{eq:even}.
For $M$ odd, $|a_*|=1$, and~\eqref{eq:unitphase} gives $f_j=-1$.
The successive phase ratios in~\eqref{eq:branch} therefore tend to $-1$, giving $\Theta_n\to\pi^2/2$ modulo $\pi^2$.

For the explicit limits~\eqref{eq:phase}, take $w=3$.
At $M\equiv4\pmod{12}$ the centers $a=1,-2$ have offset $3$ modulo six, for which $L_s(3)=0$ by oddness.
The weights at $a=-1,2,3$ are real by~\eqref{eq:weights}.
Hence $f_4=1$.
At $M\equiv5\pmod{12}$ we have $a_*=2$ and $f_5=\xi^{-1}$.
The required ratios are $f_1/f_0=\xi$ and $f_5/f_4=\xi^{-1}$.
\end{proof}

\smallskip
Assume $d\ge3$ is odd.
At $M\equiv0\pmod{4w}$ opposite interior weights are negative complex conjugates.
By~\eqref{eq:oddconstant},
\begin{equation}
 C_0=A_wD_s-2\ii L_s(1)
 \sum_{a=1}^{w-1}(-1)^a a^d\sin(\pi pa/w)\,.
 \label{eq:oddphase}
\end{equation}
The real part is nonzero because $A_w=\pm w^d$ and $D_s>0$.
To locate the phase of $C_0$ we need a lower bound on the sine sum.

\begin{lemma}\label{lem:sine}
For $d\ge3$, $w\ge2$, and $(p,w)=1$,
\begin{equation}
 \left|\sum_{a=1}^{w-1}(-1)^a a^d\sin(\pi pa/w)\right|\ge1\,.
\end{equation}
\end{lemma}
\begin{proof}
Absorb $(-1)^a$ into the sine and reverse the order by setting $k=w-a$.
Since $w(\pi+\pi p/w)$ is an integer multiple of $\pi$, the sum is, up to sign,
$\sum_{k\ge1}b_k\sin(kx)$, where $b_k=\max(w-k,0)^d$ and $x$ is congruent to $\pm(\pi+\pi p/w)$ modulo $2\pi$, chosen in $(0,\pi)$.
In particular, $\sin x\ge\sin(\pi/w)\ge2/w$.

By convexity, $\Delta^2b_j=b_j-2b_{j+1}+b_{j+2}\ge0$.
Twice telescoping the finite sequence gives
\begin{align}
 \sum_{k\ge1}b_k\sin(kx)
 &=\sum_{j\ge1}\Delta^2 b_j\sum_{k=1}^j(j+1-k)\sin(kx)\,,\notag\\
 \sum_{k=1}^j(j+1-k)\sin(kx)
 &=\frac{(j+1)\sin x-\sin((j+1)x)}{2-2\cos x}\ge0\,.
\end{align}
The inequality follows from $|\sin(mx)|\le m\sin x$ for positive integers $m$.
The $j=1$ term alone gives $\Delta^2 b_1\sin x$.
It equals one for $w=2$.
For $w\ge3$ the binomial expansion about $w-2$ gives $\Delta^2 b_1\ge d(d-1)(w-2)^{d-2}$.
After multiplication by $2/w$ this is at least four.
\end{proof}

\begin{proof}[Proof of Theorem~\ref{thm:phase} for odd $d\ge3$]
Since $s=d-1\ge2$ is even, $L_s(1)>1$.
Lemma~\ref{lem:sine} implies $|\operatorname{Im} C_0|>2$.
For the real part, the mean value theorem in~\eqref{eq:D} gives
\begin{equation}
 0<w^{s+1}D_s
 \le 2s\left(\frac{w}{2w-1}\right)^{s+1}\zeta_{\mathrm R}(s+1)
 \le 2s(2/3)^{s+1}\zeta_{\mathrm R}(s+1)<2\,,
 \label{eq:endbound}
\end{equation}
where $\zeta_{\mathrm R}$ is the Riemann zeta function.
For the last inequality, $s(2/3)^{s+1}$ is nonincreasing for integers $s\ge2$ and $\zeta_{\mathrm R}(3)<3/2$.
Thus $0<|\operatorname{Re} C_0|<|\operatorname{Im} C_0|$.
The number $C_0$ lies on neither an axis nor a diagonal, so $f_0=\ph(C_0)^4\ne\pm1$.
This contradicts~\eqref{eq:geometric} at $j=0$, since $f_{-1}f_1=1$ by~\eqref{eq:unitphase}.
This proves the obstruction for every odd $d\ge3$.
\end{proof}

\subsection{One figure-eight companion}\label{sec:one}
The leading quadratic sum never vanishes, so the constant term in~\eqref{eq:single} controls the rate of convergence.

\begin{lemma}\label{lem:U}
For $d=1$ and every $M\in\ZZ$, we have $U_M\ne0$.
\end{lemma}
\begin{proof}
Put $\tau=\exp(2\pi\ii p/(4w))$.
By~\eqref{eq:weights},
\begin{equation}
 U_M=(-1)^{1+wM}\sum_{|a|<w}a\chi(a)\,,\qquad
 \chi(a)=(-1)^{a(1+(p-1)M)}\tau^{-Ma^2+2a}\,.
 \label{eq:chi}
\end{equation}
Reduce modulo a maximal ideal of $\ZZ[\tau]$ above $2$.
The image of $\tau$ has order equal to the odd part $u$ of $w$.
Indeed, all roots of unity of order a power of two reduce to one.
A nontrivial root $y$ of odd order $m$ cannot reduce to one, since $1+y+\cdots+y^{m-1}=0$ would give $1=0$.

For $u>1$, a root $x$ of order $u$ in the residue field, and $(t,u)=1$, we claim that
\begin{equation}
 \sum_{b\bmod u}x^{-Mb^2+tb}\ne1\,.
 \label{eq:char2}
\end{equation}
If $g=(M,u)>1$, translation by $u/g$ multiplies the sum by $x^{tu/g}\ne1$, so the sum is zero.
Otherwise completing the square gives $x^{t^2/(4M)}$ times $\sum_{b\bmod u}x^{-Mb^2}$, with division modulo $u$.
The latter sum is one by pairing $b$ and $-b$, and the first factor is different from one.
For odd $w$, the odd integers in $|a|<w$ represent each nonzero residue modulo $w$ once.
Thus the sum in~\eqref{eq:chi} reduces to the sum in~\eqref{eq:char2} with $t=2$ minus one, proving the claim in this case.

Suppose now that $w$ is even, so $p$ is odd and $\tau$ has order $4w$.
For $1\le a<w$ we have
\begin{equation}
 \chi(a-w)=-(-1)^{Ma}\ii^{-pMw}\chi(a)\,.
\end{equation}
If $M$ is even, pairing $a$ with $a-w$ gives $w\sum_{a=1}^{w-1}\chi(a)$ in~\eqref{eq:chi}.
The quotient by $w$ reduces to one, since including $a=0$ gives $w/u$ copies of each residue modulo $u$ and $w/u$ is even.

For odd $M$, use the automorphism $\tau\mapsto\tau^{1+2w}=-\tau$, which exists since $(1+2w,4w)=1$.
It multiplies $\chi(a)$ by $(-1)^a$.
Vanishing would therefore force the even part of the sum in~\eqref{eq:chi} to vanish.
When $4\mid w$, pairing the even indices as above and dividing by $w$ again gives one after reduction, since $w/(2u)$ is even.
When $w=2u$ with $u>1$ odd, put $a=2b$.
The even part divided by two is $\sum_{|b|<u}b(\tau^4)^{-Mb^2+b}$.
Its reduction is nonzero by~\eqref{eq:char2} with $t=1$ and $x$ the image of $\tau^4$.
Finally, for $w=2$ the terms $a=\pm1$ give $|U_M|=2$.
\end{proof}

Consequently, on every class $j$,
\begin{equation}
 f_j=\kappa\,\ph(U_j)^4\,,\qquad
 \kappa=\ph\!\left(\sqrt{\frac{\pi}{-z}}\right)^4\,.
 \label{eq:singlephase}
\end{equation}
Pairing opposite indices in~\eqref{eq:weights} gives
\begin{equation}
 U_M=2\ii(-1)^{1+wM}\sum_{a=1}^{w-1}
 (-1)^{a(1+(p-1)M)}a\sin(\pi pa/w)\,\e^{-\ii\pi pMa^2/(2w)}\,.
 \label{eq:quadratic}
\end{equation}

\begin{proof}[Proof of Theorem~\ref{thm:phase} for $d=1$]
We first evaluate the two convergent cases.
For $w=2$ there is just one term in~\eqref{eq:quadratic}.
For $w=3$ and even $p$ the two terms differ by a real factor.
Explicitly,
\begin{align}
 U_M&=2\ii\sin(\pi p/2)\,\e^{-\ii\pi pM/4}
 &&(w=2)\,,\label{eq:U2}\\
 U_M&=2\ii\sin(\pi p/3)\,\e^{-\ii\pi pM/6}
 \big[1+2(-1)^{M(1+p/2)}\big]
 &&(w=3\,,\ 2\mid p)\,.\label{eq:U3}
\end{align}
Neither vanishes.
Taking fourth powers of the unit phases gives the last two limits in~\eqref{eq:classification}.

Now let $p$ be odd and $w>2$.
Write $X$ and $Y$ for the even and odd parts, respectively, of the sum $\sum_{a=1}^{w-1}(-1)^a a\sin(\pi pa/w)$.
Up to nonzero real factors, $U_0,U_w,U_{2w}$ are $\ii(X+Y)$, $\ii(X+\ii^{-p}Y)$, and $\ii(X-Y)$.
Differentiating a finite geometric sum gives
\begin{equation}
 \sum_{a=1}^{w-1} a\sin(\pi k a/w)
 =(-1)^{k+1}\frac w2\cot\frac{\pi k}{2w}\,,\qquad k\in\ZZ\setminus 2w\ZZ\,.
\end{equation}
Use $k=p+w,p$ for $X+Y,X-Y$, respectively.
These quantities are nonzero and have distinct absolute values, since $(p,w)=1$ and $w>2$.
Thus $XY\ne0$ and $|X|\ne|Y|$.
It follows that $f_0=f_{2w}=\kappa$ while $f_w^2\ne\kappa^2$, which excludes a geometric progression.

It remains to consider even $p=2t$, so $w$ is odd.
Let $\omega=\e^{2\pi\ii/w}$.
On even classes $M=2j$, pairing $a$ with $w-a$ in~\eqref{eq:quadratic} gives
\begin{equation}
 U_{2j}=-w\mathcal G_j\,,\qquad
 \mathcal G_j=\sum_{a=1}^{w-1}(-1)^a\omega^{ta-tja^2}\,.
 \label{eq:P}
\end{equation}
Indeed, the coefficients of the two exponentials from the sine combine with factors $a$ and $w-a$.
The sum $\mathcal G_0$ is purely imaginary and nonzero by the cotangent formula above.
In particular, $f_0=f_{2w}=\kappa$.
If the phase converges, then $f_{2j}=\kappa v^j$ with $v^w=1$.

Fractions in subscripts and in exponents of $\omega$ or $v$ use inverses modulo $w$.
Completing the square in~\eqref{eq:P} gives
\begin{equation}
 \mathcal G_{1/2}=1-\omega^{t/2}\,,\qquad
 \mathcal G_{1/4}=x^4-2x^3+1\,,\qquad x=\omega^{t/4}\,.
 \label{eq:short}
\end{equation}
To see this, the full sum of $(-1)^b\omega^{-tj b^2}$ over $0\le b<w$ is one by pairing $b$ with $w-b$ for $b\ne0$.
For $j=1/2$ the substitution $b=a-1$ omits $w-1$.
For $j=1/4$ the substitution $b=a-2$ omits $w-2,w-1$ and adds $-1$.
These changes give~\eqref{eq:short} with the indicated signs.

Since $\ph(1-\omega^{t/2})^4=\omega^t$, we obtain $v^{1/2}=\omega^t$ and hence $v^{1/4}=x^2$ in the group of $w$th roots.
By Lemma~\ref{lem:U}, $\mathcal G=\mathcal G_{1/4}$ is nonzero, so $(\mathcal G/\overline{\mathcal G})^2=x^2$.
Consequently $\mathcal G=\pm x\overline{\mathcal G}$.
Multiply by $x^3$ and reduce modulo a maximal ideal of $\ZZ[x]$ above $2$.
Writing $\bar x_2$ for the image of $x$, we get
\begin{equation}
 (1+\bar x_2^3)(1+\bar x_2^4)=0\,.
 \label{eq:reduction}
\end{equation}
The image retains order $w$ by the odd-order argument in Lemma~\ref{lem:U}.
Thus~\eqref{eq:reduction} forces $w=3$.
This completes the phase classification.
\end{proof}

\begin{proof}[Proof of Theorem~\ref{thm:ratio}]
For $d\ge2$,~\eqref{eq:even} and~\eqref{eq:oddphase} give a nonzero limit of $B_M$ at $M\equiv0\pmod{4w}$.
Thus $|W_{M-1}|/T_M^d\asymp M^{-d}$ there.
On the adjacent classes it is of order $M^{-1}$ by~\eqref{eq:unit}.
Since $T_{M+1}/T_M\to\e^{V/(2\pi)}$ by~\eqref{eq:Tgrowth}, this proves~\eqref{eq:modratio}.

For $d=1$,~\eqref{eq:single} and~\eqref{eq:Tgrowth} give $\log|W_n|/n\to V/(2\pi)$.
The ratio cannot tend to zero, since that would force eventual geometric decay.
A nonzero limit requires convergence in~\eqref{eq:branch}.
For each residue class put
\begin{equation}
 u_M=\frac{1}{H}\sqrt{\frac{\pi}{-z}}\,U_M\,,\qquad
 v_M=\frac{2A_w}{H}\,,\qquad b_M=\frac{v_M}{u_M}\,.
 \label{eq:uv}
\end{equation}
By Lemma~\ref{lem:U}, these periodic quantities are all nonzero.
Using $B_M=\sqrt M\,u_M+v_M+O(M^{-1/2})$ in~\eqref{eq:normalize}, together with~\eqref{eq:Tgrowth} and~\eqref{eq:framephase}, gives
\begin{equation}
 Q_n=\e^{V/(2\pi)-\ii\pi pw/2}\,\frac{U_{M+1}}{U_M}
 \left(1+\frac{b_{M+1}-b_M}{\sqrt M}+O(M^{-1})\right)\,.
 \label{eq:rate}
\end{equation}
In~\eqref{eq:U3} the real bracket is constant if $p\equiv2\pmod4$.
If $4\mid p$, the ratio of successive brackets alternates between $-1/3$ and $-3$.
Inserting~\eqref{eq:U2} and~\eqref{eq:U3} now gives~\eqref{eq:complexlimit} and excludes the remaining case.
In the convergent cases $v_{M+1}/v_M=\e^{\ii\pi pw/2}$ is real whereas $U_{M+1}/U_M=\e^{-\ii\pi p/(2w)}$ is nonreal.
Thus $|b_{M+1}-b_M|$ is positive and periodic, proving the sharp error estimate.
\end{proof}

\section{The cabling identity}
\label{sec:identity}

\subsection{The signed companion colors}

Write $L=L_{p,w,d}$ and use the quantum integer
\begin{equation}
 [m]_q=\frac{q^{m/2}-q^{-m/2}}{q^{1/2}-q^{-1/2}}\,.
\end{equation}
At generic $q$, the cabling formula expresses the unreduced invariant as a sum over the colors that arise from winding the Wilson line $w$ times~\cite{morton1995coloured,kalfagianni2015knot}.
We set $v=q^{-1}$ in the cabling formula of~\cite{kalfagianni2015knot} and use the sign convention for $p$ in~\cite{hang2026cable}.
Multiplicativity under connected sum gives
\begin{align}
 [n]_qJ_n(L;q)
 &=q^{-pw(n^2-1)/4}
   \sum_{k\in I_n}q^{pk(wk+1)}[m_k]_q\,J_{|m_k|}(E;q)^d\,,
 \label{eq:generic}\\
 I_n&=\left\{-\frac{n-1}{2},-\frac{n-1}{2}+1,\ldots,\frac{n-1}{2}\right\}\,,
 \qquad m_k=1+2wk\,.
 \label{eq:colors}
\end{align}
The colors $m_k$ are signed integers and cannot vanish for $w\geq2$.
Their signs enter through $[-m]_q=-[m]_q$.
For a positive companion color $u$, the Habiro--L{\^e} formula reads~\cite{habiro2000colored,le2016colored,murakami2011introduction}
\begin{equation}
 J_u(E;q)=\sum_{\ell=0}^{u-1}
 \prod_{v=1}^{\ell}\left(q^u+q^{-u}-q^v-q^{-v}\right)\,.
 \label{eq:habirogeneric}
\end{equation}

For the unknot companion, setting the last factor in~\eqref{eq:generic} to one gives the torus knot formula.
For example, $(p,w,n)=(3,2,2)$ gives $q^{-1}+q^{-3}-q^{-4}$, fixing the crossing convention.
At~\eqref{eq:scale} the torus knot sum is $O(M^2)$ after division by $[n]_q$, so its normalized logarithmic growth has limit superior at most zero.

\subsection{The shifted specialization}
Implicit constants may depend on $p,w,d,\lambda$ unless otherwise indicated.
Write $q=q_n(\lambda)$.
Since $R-n=1-\lambda h$, we have
\begin{equation}
 [n]_q=\frac{\sin(\pi(1-\lambda h)/R)}{\sin(\pi/R)}\longrightarrow1\,.
 \label{eq:dimension}
\end{equation}
We can divide by $[n]_q$ directly.
For $\lambda=1$ the order of $q$ is $M^2-1$, since $M$ and $M^2-1$ are coprime.
For general $\lambda$ we use the following elementary substitute for the order calculation.

\begin{lemma}\label{lem:distance}
For fixed $\Xi>0$ and sufficiently large $M$, every integer $t$ with $0<|t|\le \Xi M$ satisfies
\begin{equation}
 \dist(t/R,\ZZ)\gg_{\Xi,\lambda} M^{-2}\,.
 \label{eq:distance}
\end{equation}
\end{lemma}
\begin{proof}
Let $b$ be the nearest integer to $t/R$, so that $|b|=O_\Xi(1)$.
If $t\ne bM$, the absolute value of $t-bR=(t-bM)+b\lambda h$ is at least $1/2$ for large $M$.
If $t=bM$, it is at least $|\lambda|h$ since $b\ne0$.
Dividing by $R$ proves the claim.
\end{proof}

In particular, none of the factors in~\eqref{eq:habirogeneric} vanishes for the companion colors~\eqref{eq:colors}, because $0<u\pm v\le 2wM+2$ for $1\le v<u$.
The size of the factors close to zero will determine the powers of $M$ in the asymptotics.

The signed colors in~\eqref{eq:colors} form the set
\begin{equation}
 \calI=\{m\in\ZZ:\ 1-w(M-2)\le m\le 1+w(M-2)\,,\
                  m\equiv1+wM\pmod H\}\,.
 \label{eq:signed}
\end{equation}
Using $k(wk+1)=(m_k^2-1)/(4w)$ in~\eqref{eq:generic} gives
\begin{equation}
 W_n=\Omega_M\sum_{m\in\calI}
 \e^{\ii\pi\beta m^2/R}\frac{\sin(\pi m/R)}{\sin(\pi n/R)}
 J_{|m|}(E;q)^d\,.
 \label{eq:cable}
\end{equation}
The cosine in the figure-eight product is periodic in the color with period $R$, whereas the sine in~\eqref{eq:cable} changes sign on translation by $R$.
Since each figure-eight value is real, replacing $p$ by $-p$ conjugates $W_n$ and $B_M$.

\section{Uniform asymptotics for the figure-eight knot}
\label{sec:local}

\subsection{Locating the dominant products}

Let us first determine which companion colors can contribute at the figure-eight rate.
With $u=|m|$, we write~\eqref{eq:habirogeneric} as
\begin{align}
 J_u(E;q)&=\sum_{\ell=0}^{u-1}P_\ell(u)\,,\notag\\
 P_\ell(u)&=\prod_{v=1}^{\ell}
 \big[2\cos(2\pi u/R)-2\cos(2\pi v/R)\big]\,.
 \label{eq:habiro}
\end{align}
We compare $P_\ell(u)$ with the weights $S_\ell^2$ in~\eqref{eq:T}.
At $R=M$, their sum $T$ is $J_M(E;\zeta_M)$.

\begin{lemma}\label{lem:T}
For every fixed real $\lambda$, including zero, $T$ satisfies~\eqref{eq:Tgrowth}.
\end{lemma}
\begin{proof}
Put $F(y)=\int_0^y \log|2\sin\pi t|\,\dd t$.
It is odd and periodic of period one, with a unique nondegenerate maximum modulo one at $y_*=5/6$.
On $0\le\ell<M$, comparison of the sum and integral of $\log|2\sin\pi t|$ on each interval of monotonicity gives
$\log S_\ell^2=2RF(\ell/R)+O(\log M)$.
The cells at the logarithmic singularities contribute at most $O(\log M)$, since $v/R$ with $1\le v<M$ stays at distance $\gg M^{-1}$ from an integer.
For the Lobachevsky function $\Lambda(\theta)=-\int_0^\theta\log|2\sin t|\,\dd t$, we have
\begin{equation}
 4\pi F(y_*)=4\Lambda(\pi/6)=6\Lambda(\pi/3)=V\,.
\end{equation}
The middle identity follows by applying the duplication formula for the sine under the integral.
The last identity uses the decomposition of the figure-eight complement into two regular ideal tetrahedra~\cite{murakami2011introduction}.
Put $K_M=\sqrt M\log M$.
The terms outside $|\ell-Ry_*|\le2K_M$ are smaller than $\exp(2RF(y_*))$ by every power of $M$, since $F''(y_*)=-\pi\sqrt3$.
In the central window write $y=\ell/R$ and $\phi(t)=\log(\sin(\pi t)/(\pi t))$, extended smoothly at zero.
Stirling's formula for $(2\pi/R)^\ell\ell!$ and Euler--Maclaurin summation of $\phi(v/R)$ give
\begin{equation}
 S_\ell^2=2R\sin(\pi y)\,\e^{2RF(y)}(1+O(R^{-1}))\,.
\end{equation}
In fact, the endpoint correction to the sum of $\phi$ is $\phi(y)/2$ since $\phi(0)=0$.
To retain the first relative error, set $t=(\ell-Ry_*)/\sqrt R$ and expand in the same window.
Since $2\sin(\pi y_*)=1$ and $|t|^3/\sqrt R=o(1)$ uniformly, we obtain
\begin{align}
 \frac{S_\ell^2}{R\e^{2RF(y_*)}}
 &=\e^{-\pi\sqrt3\,t^2}
 \left(1+\frac{\mathcal P(t)}{\sqrt R}
 +O\!\left(\frac{1+|t|^6}{R}\right)\right)\,,\notag\\
 \mathcal P(t)&=2\pi\cos(\pi y_*)t+\tfrac13 F^{(3)}(y_*)t^3\,.
\end{align}
Extend the Gaussian sums to the full translated lattice at a cost smaller than every power of $R^{-1}$.
For each product $f$ of a polynomial and the Gaussian, the trapezoidal rule with mesh $R^{-1/2}$ has error $O(R^{-1}\int_{\RR}|f''(t)|\,\dd t)$ uniformly in the translation, by summing the error on each interval.
The odd correction integrates to zero.
The leading integral is $3^{-1/4}$, so
\begin{equation}
 T=3^{-1/4}R^{3/2}\e^{RV/(2\pi)}(1+O(R^{-1}))\,.
\end{equation}
Since $R=M+O(M^{-1})$, this proves~\eqref{eq:Tgrowth}.
\end{proof}

We keep $K_M=\sqrt M\log M$ and $F$ as in the proof and assume $\lambda\ne0$.
For $1\le u\le1+w(M-2)$ and $0\le\ell<u$, we have uniformly
\begin{equation}
 \log |P_\ell(u)|=R\big[F((\ell+u)/R)+F((\ell-u)/R)\big]+O(\log M)\,.
 \label{eq:envelope}
\end{equation}
Indeed, the two strings have factors $2\sin(\pi(v\pm u)/R)$.
Outside the cells touching a logarithmic singularity, monotone sum-integral comparison on each half period costs $O(\log M)$.
The lower integration limits cancel by the oddness of $F$.
Each string meets at most $2w+3$ integers, with at most four cells per integer within one mesh width of a singularity.
On these cells $R\int_0^{2/R}|\log t|\,\dd t=O(\log M)$ bounds the singular part.
Lemma~\ref{lem:distance} bounds each sample by the same order, since $v\pm u\ne0$.

By periodicity, compactness, and $F''(y_*)<0$, there is a $\kappa_F>0$ such that
\begin{equation}
 F(y_*)-F(y)\ge \kappa_F\,\dist(y-y_*,\ZZ)^2\qquad(y\in\RR)\,.
 \label{eq:decay}
\end{equation}
Choose nearest lifts $y_*+k_\pm$ to $(\ell\pm u)/R$ and solve $\ell_0\pm u_0=R(y_*+k_\pm)$.
The sum of the squared distances in~\eqref{eq:decay} is $2[(\ell-\ell_0)^2+(u-u_0)^2]/R^2$.
This bound also applies on the boundary of the summation range.
By quadratic decay in~\eqref{eq:envelope}, $P_\ell(u)=O_{\alpha_0}(TM^{-\alpha_0})$ for every fixed $\alpha_0>0$ unless $(u,\ell)$ lies within distance $K_M$ in the maximum norm of one of the centers
\begin{equation}
 (aM,(j+5/6)M)
 \quad\text{or}\quad ((a+1/2)M,(j+1/3)M)\,,\qquad a,j\in\ZZ\,.
 \label{eq:windows}
\end{equation}
These are the simultaneous maxima of the two terms in~\eqref{eq:envelope} with $R$ replaced by $M$, a change of $O(M^{-1})$ in each coordinate.
In the first case $1\leq a\leq w$ and $0\leq j<a$.
The bound $\ell<u$ excludes $a=0$ in the first case.
In the second case $0\le a<w$ and $0\le j\le a$.
Every contributing window in $\ell$ stays a fixed positive fraction of $M$ from the truncation endpoints.

It is important to retain both sets of centers at this stage.
An estimate of the absolute value of each summand would give the same exponential order in the two regions.
Their contributions differ because the factors of~\eqref{eq:habiro} change sign.

\subsection{Cancellation at the half-integer centers}

\begin{lemma}\label{lem:half}
If $|u-aM|>K_M$ for every $1\le a\le w$, then $J_u(E;q)/T=O_{\alpha_0}(M^{-\alpha_0})$ for every fixed $\alpha_0>0$, uniformly in the cabling range.
\end{lemma}

\begin{proof}
By~\eqref{eq:envelope} it suffices to sum over length windows of radius $2K_M$ in the second family.
In the second case of~\eqref{eq:windows}, set $D_\ell=(-1)^\ell P_\ell(u)$.
On this window,
\begin{equation}
 D_{\ell+1}=(1+v_\ell)D_\ell\,,\qquad
 1+v_\ell=2\cos(2\pi(\ell+1)/R)-2\cos(2\pi u/R)\,.
\end{equation}
Thus $v_\ell=O(K_M/M)$ and $\Delta^k v_\ell=O_k(M^{-k})$ for $k\geq1$, where $\Delta$ is the forward difference.
The product rule applied to $\Delta D_\ell=v_\ell D_\ell$ gives
$|\Delta^kD_\ell|\leq C_k(K_M/M)^k |D_\ell|$ for each fixed $k$ in the interior.
Indeed, $|D_{\ell+j}|\ll_j |D_\ell|$ for fixed $j\ge0$, and $M^{-j}\le (K_M/M)^{j+1}$ for $j\ge1$.
Induction using the finite-difference product rule therefore gains a factor $K_M/M$ at each step.
Extend $D_\ell$ by zero outside $|\ell-(j+1/3)R|\le2K_M$.
At most $2k$ differences straddle the edges, each bounded by $2^k$ times the largest value within $k$ steps of an edge.
By~\eqref{eq:envelope} and~\eqref{eq:decay} these terms are $O_{\alpha_0}(TM^{-\alpha_0})$.
For the resulting finitely supported sequence we have
\begin{equation}
 \sum_\ell(-1)^\ell D_\ell
 =\left(-\frac12\right)^k\sum_\ell(-1)^\ell\Delta^kD_\ell\,.
\end{equation}
The envelope~\eqref{eq:envelope} bounds $|D_\ell|/T$ by a fixed power of $M$.
If $|D_\ell|/T=O(M^\nu)$, the sum divided by $T$ is $O_k(K_M M^\nu(K_M/M)^k)$ up to negligible boundary terms.
For any given $\alpha_0$, choosing $k>2\alpha_0+2\nu+1$ makes this $O_{\alpha_0}(M^{-\alpha_0})$.
\end{proof}

\subsection{A uniform approximation near the integer multiples}

\begin{proposition}\label{prop:local}
Put $K_M=\sqrt M\log M$ and $q=q_n(\lambda)$ for fixed real $\lambda\ne0$.
Let $m=aM+r$ with $a,r\in\ZZ$, $1\le |m|\le 1+w(M-2)$, $1\le |a|\le w$, and $|r|\le K_M$.
For any fixed $\alpha_0>0$ we have uniformly
\begin{align}
 \frac{J_{|m|}(E;q)}{T}
 &=(-1)^r\frac{a\lambda h}{r+a\lambda h}\exp(-\pi\sqrt3\, h r^2)
      \big(1+O_{w,\lambda}(\err_M(r))\big)+O_{w,\lambda,\alpha_0}(M^{-\alpha_0})\,,
 \label{eq:local}\\
 \err_M(r)&=\frac{1+r^2}{M^2}+\frac{r^4}{M^3}\,.
 \label{eq:remainder}
\end{align}
\end{proposition}

For $r=0$ the ratio in~\eqref{eq:local} tends to one, whereas for fixed $r\ne0$ it is of order $M^{-1}$.
We keep the additive remainder separate because the Gaussian can be smaller than any power of $M$ near $|r|=K_M$.

\begin{proof}
Write $m=aR+x$ with $x=r+a\lambda h$.
The even dependence of~\eqref{eq:habiro} on $m$ allows either sign.
In the first window $|\ell-5R/6|\leq 2K_M$, the exact product becomes
\begin{equation}
 \frac{P_\ell(|m|)}{S_\ell^2}
 =\prod_{v=1}^{\ell}\left(1-\frac{\sin^2(\pi x/R)}{\sin^2(\pi v/R)}\right)\,.
 \label{eq:sincstart}
\end{equation}
As before, let $y=\ell/R$ and $\phi(t)=\log(\sin(\pi t)/(\pi t))$.
Euler's sine product isolates the zero at each nonzero integer $x$ exactly.
The quotient inside the logarithm below is positive, since $|x|<\ell$ and $\ell+|x|<R$ imply agreement of the signs.
\begin{align}
 \log\frac{P_\ell(|m|)}{S_\ell^2\,\frac{\sin(\pi x)}{\pi x}}
 &=\sum_{v=1}^{\ell}\left[\phi\!\left(\frac{v+x}{R}\right)
 +\phi\!\left(\frac{v-x}{R}\right)-2\phi\!\left(\frac vR\right)\right]\notag\\
 &\quad -\sum_{v>\ell}\log(1-x^2/v^2)\notag\\
 &=\frac{x^2}{R}\phi'(y)+\frac{x^2}{\ell}
   +O\!\left(\frac{x^2}{M^2}+\frac{x^4}{M^3}\right)\notag\\
 &=\frac{\pi x^2}{R}\cot(\pi y)
   +O\!\left(\frac{x^2}{M^2}+\frac{x^4}{M^3}\right)\,.
 \label{eq:taylor}
\end{align}
The penultimate line uses a Riemann sum for $\phi''$, with $\phi'(0)=0$, and the estimate $\sum_{v>\ell}v^{-2}=1/\ell+O(\ell^{-2})$.
The remaining derivatives of $\phi$ needed for the Taylor remainder are bounded on a fixed compact subinterval of $(-1,1)$.

Let us average~\eqref{eq:taylor} after exponentiation with weights $S_\ell^2/T$.
With $Y=\ell/R-y_*$ the central estimate in Lemma~\ref{lem:T} gives $S_\ell^2/T\ll M^{-1/2}\exp(-\kappa_F MY^2)$ there.
The other terms have total mass $O_{\alpha_0}(M^{-\alpha_0})$ for every $\alpha_0$.
Comparison with the second Gaussian moment gives $\av Y^2=O(M^{-1})$.
For $g(y)=4\sin^2(\pi y)-1$, telescope $S_{\ell+1}^2-S_\ell^2=S_\ell^2g((\ell+1)/R)$ on the central window.
Both boundary terms are negligible, so Taylor expansion gives
\begin{equation}
 g'(y_*)\big(\av Y+R^{-1}\big)
 =O(\av Y^2+R^{-2})+O_{\alpha_0}(M^{-\alpha_0})\,.
\end{equation}
Since $g'(y_*)=-2\pi\sqrt3$, this proves $\av Y=O(M^{-1})$.

In the central window define
\begin{equation}
 \mathcal X=\frac{\pi x^2}{R}\big[\cot(\pi y)+\sqrt3\big]
\end{equation}
and set $\mathcal X=0$ outside it.
The first two moments just obtained imply
\begin{equation}
 \av \mathcal X=O\!\left(\frac{x^2}{M^2}\right)\,,
 \qquad
 \av \mathcal X^2=O\!\left(\frac{x^4}{M^3}\right)\,.
\end{equation}
Since $\sup|\mathcal X|=O(\log^3 M/\sqrt M)=o(1)$, we may expand $\e^{\mathcal X}=1+\mathcal X+O(\mathcal X^2)$ uniformly.
The sine factor that was extracted in~\eqref{eq:taylor} is
\begin{equation}
 \frac{\sin(\pi x)}{\pi x}
 =(-1)^r\frac{a\lambda h}{r+a\lambda h}\big[1+O(h^2)\big]\,.
\end{equation}
Replacing $x^2/R$ by $r^2/M$ costs $O((1+|r|)/M^2)$.
Combining these estimates with~\eqref{eq:taylor} gives the first term of~\eqref{eq:local} for the central window.

To justify inclusion of the later windows in~\eqref{eq:local}, compare $P_{\ell+jM}$ with $P_\ell$ for $\ell$ in the first window and $1\leq j<|a|$.
We take the later windows to be translates of the first by $jM$.
Every added block of length $M$ consists of two sine products with arguments $(v\pm x)/R$.
In each product, exactly one $v\pm r$ is a multiple of $M$ and its sine is $O(M^{-2})$.
The product of the remaining $M-1$ absolute factors is $M(1+O(\log M/M))$.
Indeed, $(v\pm x)/R-(v\pm r)/M=O(M^{-2})$, so the assertion follows by comparison with $\prod_{b=1}^{M-1}2\sin(\pi b/M)=M$, since the relative error at residue $b$ is $O(1/(M\min(b,M-b)))$.
Thus each sine product is $O_{w,\lambda}(M^{-1})$, and their product costs $O_{w,\lambda}(M^{-2})$ per block.
The first-window terms have a common sign by~\eqref{eq:sincstart}, so this relative bound survives summation.
The remaining length indices contribute $O_{\alpha_0}(M^{-\alpha_0})$ after division by $T$, by~\eqref{eq:envelope}.
This proves the proposition.
\end{proof}

\subsection{The finite-color correction}

Putting $(a,r)=(1,-1)$ in Proposition~\ref{prop:local} gives
\begin{equation}
 \frac{J_n(E;q_n(\lambda))}{T}
 =\frac{\lambda}{M-\lambda}\,\e^{-\pi\sqrt3/M}
 \left[1+O\!\left(\frac{1}{M^2}\right)\right]\,.
 \label{eq:figure}
\end{equation}
Thus the prefactor of the figure-eight exponential changes from order $n^{3/2}$ to order $n^{1/2}$.
By Lemma~\ref{lem:T},
\begin{equation}
 \calV_n(E;q_n(\lambda))
 =V+\frac{\pi\log n+V+2\pi\log|\lambda|-\frac{\pi}{2}\log3}{n}
 +o(n^{-1})\,.
 \label{eq:correction}
\end{equation}
This proves~\eqref{eq:faster} and exhibits the first dependence on the magnitude of the shift.
The expansion assumes $\lambda$ fixed and nonzero.

\section{Summing over companion colors}
\label{sec:lattice}

\subsection{The two ends of the cabling sum}

We can now return to~\eqref{eq:cable}.
The estimates of Section~\ref{sec:local} localize the companion colors to neighborhoods of nonzero multiples of $M$.
A loss of a fixed power of $M$ in the number of colors or the sine ratio is harmless in the discarded regions, since we can take $\alpha_0$ arbitrarily large.
For each $a$, set $r_a=1+(w-a)M$.
Near $aM$ the allowed offsets $r$ belong to
\begin{equation}
 \calO_a=
 \begin{cases}
 r_a+H\ZZ & 0<|a|<w\,,\\
 \{1-Hj:j\geq1\} & a=w\,,\\
 \{1+Hj:j\geq1\} & a=-w\,.
 \end{cases}
 \label{eq:offsets}
\end{equation}
In these expressions, the original window $|r|\leq K_M$ is implicit.
After insertion of the Gaussian in~\eqref{eq:local} the offset ranges can be extended as displayed with superpolynomially small error.
At $a=w$, the largest possible $m$ in~\eqref{eq:signed} is $wM+1-H$, while at $a=-w$ the smallest is $-wM+1+H$.
Combining the two end ranges therefore gives $(1+H\ZZ)\setminus\{1\}$.
Extending each end to a full arithmetic progression would lose this information.

\subsection{The weighted sum}

We use $A_a$, $s$, $z$, and $B_M$ from Section~\ref{sec:phase}.
\begin{proposition}\label{prop:master}
With the offset sets~\eqref{eq:offsets}, for every fixed $\alpha_0>0$,
\begin{equation}
 B_M=\sum_{1\le |a|\le w} A_a\,\e^{\ii\pi\beta\lambda(a^2-w^2)h}
 \sum_{r\in\calO_a}\frac{\e^{zh r^2}}{(r+a\lambda h)^s}
 [1+\delta_{a,r}]+O_{\alpha_0}(M^{-\alpha_0})\,,
 \label{eq:master}
\end{equation}
where $\delta_{a,r}=O_{p,w,d,\lambda}(\err_M(r))$ on $|r|\le K_M$ and vanishes outside this window.
The total absolute contribution from the $\delta_{a,r}$ with $r\ne0$ is bounded by
\begin{equation}
 \begin{cases}
 O(h^{1/2}) & s=0\,,\\
 O(h) & s=1\,,\\
 O(h^{3/2}) & s\ge2\,.
 \end{cases}
 \label{eq:aggregate}
\end{equation}
\end{proposition}

\begin{proof}
Write $m=aM+r=aR+r+a\lambda h$ on a contributing window.
The two factors in~\eqref{eq:cable} apart from the companion polynomial obey
\begin{align}
 \frac R\pi\sin\frac{\pi m}R
 &=(-1)^a(r+a\lambda h)
 \left[1+O\!\left(\frac{1+r^2}{M^2}\right)\right]\,,\notag\\
 \frac{m^2}R&=a^2 M+2ar+h(r^2+\lambda a^2)
 +O\!\left(\frac{1+|r|}{M^2}\right)\,.
\end{align}
The sine cancels one of the $d$ factors of $r+a\lambda h$ in the denominator of~\eqref{eq:local}.
Since $H=2w$ is even and $\beta H=p$ is integral, both $(-1)^r$ and $\exp(2\pi\ii\beta ar)$ are constant on an offset class.
Inserting~\eqref{eq:local} gives~\eqref{eq:master}.
The additive errors remain negligible after taking the $d$th power and summing over $O(M)$ colors because all remaining factors after normalization are polynomially bounded.
For $k\ge0$ and $\sigma>0$, the bound
\begin{equation}
 \sum_{|r|>K_M}|r|^k\e^{-\sigma h r^2}
 \ll_{\sigma,k} M^{(k+1)/2}\e^{-\sigma\log^2 M/2}
\end{equation}
follows by retaining half the Gaussian in the sum.
It justifies extending the main term to the entire sets $\calO_a$.

For $r\ne0$ we have $|r+a\lambda h|\ge|r|/2$ for sufficiently large $M$.
Writing $\sigma=-\operatorname{Re}z>0$, we bound the errors by a constant times
\begin{equation}
 \sum_{r\ge1} r^{-s}\e^{-\sigma h r^2}
 \big[h^2(1+r^2)+h^3r^4\big]\,.
\end{equation}
Comparison with the Gaussian integrals proves~\eqref{eq:aggregate}.
For $s\ge2$ it suffices to use $r^{-s}\le r^{-2}$.
Thus the absolute error is $o(h)$ for $s\ge2$.
For $s=1$, Proposition~\ref{prop:two} will use cancellation to reach this precision.
\end{proof}

\subsection{Evaluation of the leading coefficients}

\begin{proof}[Proof of Proposition~\ref{prop:residues}]
Lemma~\ref{lem:T} proves~\eqref{eq:Tgrowth}.
First consider $d=1$.
The denominator in~\eqref{eq:master} is absent even at $r=0$.
We record a Gaussian estimate that also enters the proof for $d=3$.
For fixed $\alpha\ge0$ and $\operatorname{Re}z<0$, using the principal square root, we have
\begin{equation}
 G_\alpha(h)=\sum_{j\ge0}\e^{zhH^2(j+\alpha)^2}
 =\frac{1}{2H\sqrt h}\sqrt{\frac{\pi}{-z}}+\frac12-\alpha+O(\sqrt h)\,.
 \label{eq:em}
\end{equation}
To see this, set $f(t)=\e^{zt^2}$ and $\delta=H\sqrt h$.
Since $f''$ is integrable, Euler--Maclaurin summation gives $G_\alpha(h)=\delta^{-1}\int_{\alpha\delta}^\infty f(t)\,\dd t+f(\alpha\delta)/2+O(\delta)$.
The remainder is bounded by a constant times $\delta\int_0^\infty|f''(t)|\,\dd t$.
The integral of $f$ on the positive half-line equals $\sqrt{\pi/(-z)}/2$ by analytic continuation from $z<0$ to $\operatorname{Re}z<0$.
Expanding at the lower endpoint gives~\eqref{eq:em}.

A full lattice with representative $0\le b<H$ gives $G_{b/H}+G_{1-b/H}$.
The constant terms cancel.
The end weights have opposite signs, so the two ends give $A_w(G_{1-1/H}-G_{1+1/H})$.
Here the integral terms cancel and the constants survive.
The phase outside the inner sum in~\eqref{eq:master} differs from one by $O(h)$, producing an error of order $\sqrt h$ at most.
Together with~\eqref{eq:aggregate}, this proves~\eqref{eq:single}.

Assume $d\ge2$ from now on.
The offset $r=0$ occurs precisely when
\begin{equation}
 (a-w)M\equiv1\pmod H\,.
 \label{eq:congruence}
\end{equation}
If $(M,H)=1$, the congruence has exactly one solution $a_*$ in $-w<a_*<w$.
Indeed, the two endpoints represent the same excluded residue and $a=0$ is impossible since $w\ge2$.
The absolute sum of all nonzero offsets is $O(\log M)$, by Gaussian damping for $s=1$ and absolute convergence for $s>1$.
The single zero offset dominates by a factor of at least order $M^s/\log M$ and gives~\eqref{eq:unit}.

If $(M,H)>1$,~\eqref{eq:congruence} is insoluble.
There is no zero offset.
For even $d$, the end weights coincide.
Replacing $(r+a\lambda h)^{-s}$ by $r^{-s}$ costs $O(h)$ in absolute sum, since the difference is $O(h|r|^{-s-1})$.
Thus the end lattices combine into the complete class of $1$ with the term at $1$ removed.
The Gaussian summation converges to the principal value for $s=1$.
To see this, pair the two tails and use the uniform bound
$|(\e^{zhx^2}/x)'|\le C_z/x^2$ for $x>0$ to dominate the paired differences by $O(j^{-2})$ at $r=b\pm Hj$.
The derivative bound follows from $(1+hx^2)\exp(-\sigma hx^2)=O_\sigma(1)$.
For $s>1$ we may apply dominated convergence directly.
This gives~\eqref{eq:even} by~\eqref{eq:cot}.
The missing term supplies the nonzero algebraic constant $-A_w$, so transcendence of $\pi$ proves $C\ne0$.
For odd $d\ge3$, $s$ is even and the opposite end weights give the difference $A_wD_s$ by absolute convergence.
This proves~\eqref{eq:oddconstant}.
\end{proof}

\section{Nonvanishing and the volume estimate}\label{sec:nonzero}

\subsection{The next term for odd multiplicity}
Fix a class with $(M,H)>1$ and odd $d\ge3$.
The end constant $D_s$ in~\eqref{eq:oddconstant} is a difference of Hurwitz zeta values divided by $H^s$.
For instance, with $w=2$ and $s=2$ it equals $1-G$, where $G=\sum_{j\ge0}(-1)^j/(2j+1)^2$ is Catalan's constant.
Transcendence of $\pi$ alone gives no general way to separate such constants from algebraic multiples of $\pi^s$.
The coefficient of $h$ will allow us to eliminate the remaining one-sided sum by taking an imaginary part.
Set $D_0=2/H$ and $L_0(b)=0$, the constant terms in~\eqref{eq:em} for an end difference and a full lattice, respectively.

\begin{lemma}\label{lem:linear}
For odd $d\ge3$ and a fixed class with $(M,H)>1$, we have
\begin{align}
 B_M&=C_0+C_{1/2}\sqrt h+C_1h+o(h)\,,\label{eq:odd}\\
 C_0&=\sint A_aL_s(r_a)+A_wD_s\,,\notag\\
 C_{1/2}&=-\mathbf 1_{\{s=2\}}\,\frac{2\sqrt{-\pi z}}{H}\sint A_a\,.\notag
\end{align}
The coefficient of $h$ is
\begin{align}
 C_1={}&\sint A_a\big[\ii\pi\beta\lambda(a^2-w^2)L_s(r_a)
             -sa\lambda L_{s+1}(r_a)+zL_{s-2}(r_a)\big]\notag\\
 &+A_w\big[-sw\lambda(L_{s+1}(1)-1)+zD_{s-2}\big]\,.
 \label{eq:linear}
\end{align}
\end{lemma}

The expression~\eqref{eq:linear} holds without any assumption on $C_0$.
If one restores the common phase removed in~\eqref{eq:normalize}, the linear coefficient becomes $C_1+\ii\pi\beta\lambda w^2 C_0$.

\begin{proof}
Holding the offset classes and $A_a$ fixed, treat $h>0$ as continuous in the Gaussian sums of~\eqref{eq:master}.
The errors~\eqref{eq:aggregate} are $o(h)$.
For every nonzero $r$,
\begin{equation}
 (r+a\lambda h)^{-s}=r^{-s}-sa\lambda h\,r^{-s-1}+O(h^2|r|^{-s-2})\,.
\end{equation}
The linear term can be summed without damping at a cost of $o(h)$ by dominated convergence.
Its factor of $a$ reverses the relative sign of the ends.
They now give the full lattice with $r=1$ omitted, yielding the term proportional to $-sw\lambda$ in~\eqref{eq:linear}.
The first term in the interior brackets comes from expanding the phase in~\eqref{eq:master}.

It remains to expand the damped sums of $r^{-s}$.
Differentiation in $h$ lowers the exponent $s$ by two and multiplies the sum by $z$.
For $s\ge4$ the derivatives converge at $h=0$ by absolute summability.
For $s=2$,~\eqref{eq:em} gives on a full lattice
\begin{equation}
 z\sum_{r\equiv b\ (H)}\e^{zh r^2}
 =-\frac{\sqrt{-\pi z}}{H\sqrt h}+O(\sqrt h)\,.
\end{equation}
At the ends we obtain $z(G_{1-1/H}-G_{1+1/H})=2z/H+O(\sqrt h)$.
These derivatives are integrable at zero.
Integration gives both the square-root term and the stated values of $D_0$ and $L_0$.
Setting $h=1/M$ completes the proof.
\end{proof}

\begin{proof}[Proof of Theorem~\ref{thm:volume}]
The remaining issue is whether all three coefficients in~\eqref{eq:odd} can vanish.
Put $\eta=z/\pi=-d\sqrt3+\ii\beta$.
Divide~\eqref{eq:linear} by $A_w\eta$ and take the imaginary part.
The term $zD_{s-2}/\eta$ is real.
By~\eqref{eq:cot}, the other terms give
\begin{equation}
 \operatorname{Im}\frac{C_1}{A_w\eta}
 =\lambda\left(b_+\pi^{s+1}-\frac{sw\beta}{3d^2+\beta^2}\right)
  +b_-\pi^{s-1}\,,
 \qquad b_\pm\in\QA\cap\RR\,,
 \label{eq:projection}
\end{equation}
where $b_\pm$ are independent of $\lambda$.
The constant inside the parentheses is $sw\operatorname{Im}(1/\eta)$.
It arises from the omitted $r=1$ term and is nonzero since $p\ne0$.
For algebraic $\lambda\ne0$ the right-hand side cannot vanish by transcendence of $\pi$.
For $s=2$, $L_0=0$ implies $b_-=0$, and the same conclusion holds for every real $\lambda\ne0$.
For larger even $s$ the slope in~\eqref{eq:projection} is nonzero, so this test leaves at most one nonzero real $\lambda$ undecided per class.

We can count the classes on which this test is needed.
For odd $d$, changing $(a,M)$ to $(-a,-M)$ preserves the offset modulo $H$ and takes $A_a$ to $-\overline{A_a}$.
Since $A_{-w}=-A_w$, the end weight $A_w$ goes to $\overline{A_w}$.
Indicating the residue $j$ of $M$ explicitly in~\eqref{eq:oddconstant}, we obtain
\begin{equation}
 C_0(-j)=2\overline{A_w(j)}D_s-\overline{C_0(j)}\,.
 \label{eq:pair}
\end{equation}
As $D_s>0$, at most one member of an opposite pair can have $C_0=0$, and neither self-opposite class can vanish.
Removing the $2\varphi(2w)$ classes coprime to $H$ and the classes $0,2w$ modulo $4w$ leaves $2w-\varphi(2w)-1$ opposite pairs.
This gives the stated upper bound on the number of undecided shifts.
We know of no example where the volume estimate fails.

At $w=2$ and even $M$, the two interior weights for odd $d\ge3$ satisfy $A_1=A_{-1}$ and have modulus one.
The offset classes agree and $L_s(3)=L_s(1)>1$.
The interior sum in~\eqref{eq:oddconstant} has modulus $2L_s(1)>2$, whereas the end contribution has modulus $2^dD_s<2$ by~\eqref{eq:endbound}.
Thus $C_0\ne0$ on these classes as well.

Combining Proposition~\ref{prop:residues} and Lemma~\ref{lem:linear}, we obtain $B_M\sim c_j h^{\nu_j}$ with $c_j\ne0$ on each residue class for the parameters of Theorem~\ref{thm:volume}.
In particular, $W_n$ is eventually nonzero.
Taking logarithms in~\eqref{eq:normalize} and using~\eqref{eq:Tgrowth} proves~\eqref{eq:main} since there are finitely many classes.
\end{proof}

\begin{corollary}[Prefactor on each class]\label{cor:prefactor}
Under the hypotheses of Theorem~\ref{thm:volume}, on $M\equiv j\pmod{4w}$ we have
\begin{equation}
 W_n\sim\Omega_M\lambda^d c_j\,3^{-d/4}M^{d/2-\nu_j}\e^{MdV/(2\pi)}\,.
 \label{eq:prefactor}
\end{equation}
For $d=1$, take $c_j=u_j$ as in~\eqref{eq:uv} and $\nu_j=-1/2$ by Lemma~\ref{lem:U}.
For $d\ge2$ and $(j,H)=1$, take $c_j=A_{a_*}/(a_*\lambda)^s$ and $\nu_j=1-d$.
For the remaining classes take $(c_j,\nu_j)=(C,0)$ for even $d$, and the first nonzero coefficient and its exponent in~\eqref{eq:odd} for odd $d$.
\end{corollary}
\begin{proof}
Substitute $B_M\sim c_jh^{\nu_j}$ into~\eqref{eq:normalize} and apply~\eqref{eq:Tgrowth}.
\end{proof}

In particular, for $d\ge2$ the coefficient of $(2\pi/n)\log n$ in the volume estimate is $3d/2-1$ on the classes coprime to $H$.
On the other classes it is $d/2$ when the constant term survives.
For odd $d\ge3$ the proof allows a further loss of a half power or a full power if the constant vanishes.

\subsection{Nonvanishing for small winding numbers}\label{sec:finite}
For $2\le w\le25$ and $(M,2w)>1$, we obtain the following uniform lower bounds for the constant in~\eqref{eq:oddconstant}.
\begin{equation}
 \begin{array}{c@{\qquad}cccc}
 d & 3 & 5 & 7 & 9\\
 \midrule
 \text{Lower bound for }|C_0| & 1.794392 & 1.675581 & 1.791341 & 1.746274
 \end{array}
 \label{eq:finitebounds}
\end{equation}
Thus $\nu_j=0$ on every class with $(j,H)>1$ in this range, and~\eqref{eq:main} holds for every fixed real $\lambda\ne0$.
Since $C_0$ depends on $p$ and $M$ only modulo $4w$, we take $0\le p,j<4w$ with $(p,w)=1$ and $(j,2w)>1$, setting $M=j$ in~\eqref{eq:weights}.
For each $d$ this gives $\sum_{w=2}^{25}4\varphi(w)(4w-2\varphi(2w))=31\,824$ triples $(p,w,j)$.

We give the error bounds for the computation.
Put $K=10^{24}$ and $N=1024$.
For $L_s(b)$, $1\le b<H$, retain the $N$ terms nearest zero on each side.
For $D_s$ retain the first $N$ differences.
Multiply each retained term or difference by $K$, round down, and sum to obtain an integer $m$.
The error in the scaled sum is at most
\begin{equation}
 e_L=2N+\left\lceil\frac{2K}{H^s(s-1)(N-1)^{s-1}}\right\rceil
 \quad\text{or}\quad
 e_D=N+\left\lceil\frac{K}{(H(N+1)-1)^s}\right\rceil\,,
\end{equation}
respectively, by integral comparison for $L_s$ and telescoping after replacing $H\ell+1$ by $H(\ell+1)-1$ in the tail of $D_s$.

For each root $\e^{\ii\pi k/(2w)}$ in~\eqref{eq:weights}, take $|k|\le2w$.
The ancillary script \texttt{constant\_check.py} brackets $\pi=16\arctan(1/5)-4\arctan(1/239)$ using $24$ and $25$ terms of the alternating series and checks that the lower endpoint rounded down to a multiple of $1/K$ has error below $1/K$.
The Taylor polynomial of degree $64$ for $\e^{\ii x}$ adds an error at most $4^{65}/65!<1/K$.
After multiplication by $K$ and truncation toward zero, each coordinate has error at most $3$.

Let $X+\ii Y$ be the resulting Gaussian integer approximation to $K^2C_0$.
With $m_a,e_a$ as above for the sum multiplying $A_a$, each coordinate has error at most
$\mathcal D=\sum_{-w<a\le w,\,a\ne0}|a|^d(Ke_a+3m_a)$.
For each $d$ we minimize $(\lfloor\sqrt{X^2+Y^2}\rfloor-2\mathcal D)/K^2$ over the triples and round down to six decimal places to obtain~\eqref{eq:finitebounds}.

\section{Changing the evaluation at winding two}\label{sec:fixed}

For $w=2$ and odd $d\ge3$, Theorem~\ref{thm:phase} rules out a limiting phase at every evaluation~\eqref{eq:scale}.
We now keep the displacement from $n$ fixed.
This changes the distance to $\zeta_{n+1}$ from order $n^{-3}$ to order $n^{-2}$.
The second length window can now contribute at leading order, and the sum of the two contributions depends on $\delta$.

For $0<\delta<1$ put
\begin{equation}
 \rho=n+\delta\,,\qquad
 \widehat q_n=\e^{2\pi\ii/\rho}\,,\qquad
 \widehat W_n=J_n(L_{p,2,d};\widehat q_n)\,,\qquad
 \widehat Q_n=\frac{\widehat W_{n+1}}{\widehat W_n}\,.
\end{equation}
Define $\widehat\Theta_n$ as in~\eqref{eq:theta}, using $\widehat Q_n$.

\begin{theorem}[Fixed displacement]\label{thm:fixed}
Let $p$ and $d$ be odd, with $d\ge3$, and fix $0<\delta<1$.
Then $\widehat\Theta_n$ is eventually defined and convergent if and only if
\begin{equation}
 \delta\in\{1/10,3/10,5/10,7/10,9/10\}\,.
 \label{eq:tenths}
\end{equation}
In all five cases the limit is $\pi^2/2$ modulo $\pi^2$.
The complex ratio $\widehat Q_n$ is eventually defined with a finite limit if and only if $\delta=1/2$, in which case
\begin{equation}
 \widehat Q_n\longrightarrow\exp\!\left(\frac{dV}{2\pi}+\frac{3\pi\ii p}{4}\right)\,.
\end{equation}
\end{theorem}

\subsection{The two contributions}
Let $\widehat T_n$ denote the sum in~\eqref{eq:T} with $R=\rho$ and $0\le j\le n$.
With $s=d-1$ even, define
\begin{align}
 \mathcal L_n&=\sum_{\substack{k\in\ZZ\\ k+n\ \mathrm{odd}}}\frac{1}{(k-\delta)^s}\,,&
 D(\delta)&=\sum_{j\ge0}\frac{(-1)^j}{(2j+1+2\delta)^s}\,,\notag\\
 \psi_n&=\pi p\left(\frac{3\rho}{4}-\frac12\right)\,,&
 b&=(2\cos(5\pi\delta))^d D(\delta)\,.
\end{align}
The interior colors give the first term in the following formula, and the upper end of the folded sum gives the second.

\begin{lemma}\label{lem:fixed}
Under the hypotheses of Theorem~\ref{thm:fixed},
\begin{equation}
 \frac{\widehat W_n}{\widehat T_n^d}
 =-\frac{\sin^d(\pi\delta)}{\pi^d\delta}
 \left(\mathcal L_n\e^{\ii\psi_n}+b\right)+o(1)\,.
 \label{eq:fixedlead}
\end{equation}
\end{lemma}
\begin{proof}
For $w=2$ the absolute values of the signed colors in~\eqref{eq:signed} run once through the odd integers from $1$ to $2n-1$.
Their signs alternate, starting with a positive sign at $2n-1$.
Thus~\eqref{eq:cable}, with the framing included, gives
\begin{equation}
 \widehat W_n=
 \sum_{\substack{1\le u<2n\\u\ \mathrm{odd}}}
 (-1)^{n-(u+1)/2}
 \exp\!\left(\frac{\ii\pi p}{4\rho}(u^2-4n^2+3)\right)
 \frac{\sin(\pi u/\rho)}{\sin(\pi n/\rho)}
 J_u(E;\widehat q_n)^d\,.
 \label{eq:fixedcable}
\end{equation}

Use $S_\ell$ and $P_\ell(u)$ from~\eqref{eq:T} and~\eqref{eq:habiro} with $R=\rho$, and put $K_n=\sqrt n\log n$.
The proof of Lemma~\ref{lem:T} gives $\widehat T_n\sim 3^{-1/4}\rho^{3/2}\e^{\rho V/(2\pi)}$, since the last sample $n/\rho$ is at distance $\delta/\rho$ from one.
For the envelope~\eqref{eq:envelope} we allow exact zeros.
Indeed, for $t=v\pm u$ and $1\le v<u<2n$, a nearest integer $j$ to $t/\rho$ ranges over a fixed finite set.
The number $t-j\rho=(t-jn)-j\delta$ is either zero or bounded away from zero uniformly in $n$.
This proves~\eqref{eq:envelope} for nonzero products, and its upper bound holds trivially for zero products.
The proof of Lemma~\ref{lem:half} uses $D_{\ell+1}=(1+v_\ell)D_\ell$ without division, so the cancellation also holds when a factor vanishes.
Consequently~\eqref{eq:windows} and Lemma~\ref{lem:half} leave only
\begin{equation}
 u=an+k=a\rho+x\,,\qquad a\in\{1,2\}\,,\qquad |k|\le K_n\,,\qquad x=k-a\delta\,.
\end{equation}
Here and below we may discard errors of size $O_{\alpha_0}(n^{-\alpha_0})$ for every $\alpha_0>0$ after normalization by $\widehat T_n$ for the companion or $\widehat T_n^d$ for the cable.
Replacing $\rho$ by $n$ in the centers moves them by $O(1)$, which does not affect the quadratic tail bound.

In the first window $|\ell-5\rho/6|\le 2K_n$,~\eqref{eq:sincstart} and~\eqref{eq:taylor} give uniformly
\begin{equation}
 P_\ell(u)=S_\ell^2\,\sinc(x)\,\e^{-\pi\sqrt3\,x^2/\rho}(1+o(1))\,,
 \qquad \sinc(x)=\frac{\sin(\pi x)}{\pi x}\,.
 \label{eq:fixedfirst}
\end{equation}
Indeed, replacing $\cot(\pi\ell/\rho)$ by $-\sqrt3$ in the exponent costs $O(K_n^3/n^2)=o(1)$.
If $x$ is a nonzero integer, the factor at $v=|x|$ vanishes and~\eqref{eq:fixedfirst} holds directly.
The case $x=0$ cannot occur since $0<\delta<1$ and $k<0$ for $a=2$.

For $a=2$ there is a second window, obtained by translating the first by $n$.
The additional factors give $P_{\ell+n}(u)=P_\ell(u)\mathcal S_+\mathcal S_-$, where
\begin{equation}
 \mathcal S_\pm=\prod_{v=\ell+1}^{\ell+n}2\sin\frac{\pi(v\pm x)}{\rho}
 =(-1)^n\prod_{r=\ell+1-n\pm k}^{\ell\pm k}2\sin\frac{\pi(r+c_\pm)}{\rho}\,,
 \qquad c_+=-3\delta\,,\quad c_-=\delta\,.
\end{equation}
Replace $\rho$ by $n$ in the last product.
The finite sine product formula gives $(-1)^{\ell+1\pm k}2\sin(\pi c_\pm)$ after including the prefactor $(-1)^n$.
If $c_\pm$ is integral, both the original and the replacement vanish since the range of $r$ contains $-c_\pm$ for large $n$.
Otherwise the signs agree, and the logarithm of the ratio of the original product to its replacement is
\begin{equation}
 -\frac{\delta}{n}\sum_{r=\ell+1-n\pm k}^{\ell\pm k}
 \Upsilon\!\left(\frac{r+c_\pm}{n}\right)+O(n^{-1})
 \longrightarrow -\delta\int_{-1/6}^{5/6}\Upsilon(t)\,\dd t=0\,,
 \qquad \Upsilon(t)=\pi t\cot(\pi t)\,.
\end{equation}
The expansion is uniform since $\Upsilon$ extends smoothly across zero and all arguments stay in a compact subinterval of $(-1,1)$.
Integration by parts gives the last equality since $\log|2\sin(\pi t)|$ vanishes at both endpoints and has mean zero over a period.
Thus the two signs cancel and $\mathcal S_+\mathcal S_-=-4\sin(3\pi\delta)\sin(\pi\delta)+o(1)$ uniformly.

The first window carries $1+o(1)$ of the mass of $S_\ell^2/\widehat T_n$.
Summing~\eqref{eq:fixedfirst} and including the translated window for $a=2$ now gives
\begin{align}
 \frac{J_u(E;\widehat q_n)}{\widehat T_n}
 &=\sinc(x)\,\e^{-\pi\sqrt3\,x^2/\rho}\big(\Gamma_a+o(1)\big)+O_{\alpha_0}(n^{-\alpha_0})\,,\notag\\
 \Gamma_1&=1\,,\qquad \Gamma_2=1-4\sin(3\pi\delta)\sin(\pi\delta)\,.
 \label{eq:fixedlocal}
\end{align}
In particular this ratio is $O((1+|k|)^{-1})$ uniformly, even when $\Gamma_2=0$.
The sine ratio in~\eqref{eq:fixedcable} is $O(1+|k|)$ and tends to $(-1)^a x/\delta$ for fixed $k$.
Hence the normalized summands are dominated by a constant times $(1+|k|)^{-s}$, and we may pass to the limit term by term on each class modulo eight.

For $a=1$ the offsets satisfy $n+k$ odd, and $\sin(\pi x)=(-1)^{k+1}\sin(\pi\delta)$.
For fixed $k$ we have
\begin{equation}
 \frac{u^2-4n^2+3}{4\rho}
 =\frac{3\rho}{4}-\frac12+\frac{k-3n+1}{2}+O_k(n^{-1})\,.
\end{equation}
Since $p$ and $d$ are odd, the combined sign from~\eqref{eq:fixedcable} and~\eqref{eq:fixedlocal} is $(-1)^{n-(u+1)/2+k+(k-3n+1)/2}=(-1)^{k-n}=-1$.
The first color range therefore contributes $-(\sin(\pi\delta)/\pi)^d \mathcal L_n\e^{\ii\psi_n}/\delta+o(1)$.
For $a=2$ write $k=-1-2j$ with $j\ge0$.
The color sign is $(-1)^j$, the exponential in~\eqref{eq:fixedcable} tends to $\e^{\ii\pi p k}=-1$, and $\sin(\pi x)=\sin(2\pi\delta)$.
As $s$ is even, $x^{-s}=(2j+1+2\delta)^{-s}$, so this range contributes $-(\Gamma_2\sin(2\pi\delta)/\pi)^d D(\delta)/\delta+o(1)$.
The identity $\Gamma_2\sin(2\pi\delta)=2\sin(\pi\delta)\cos(5\pi\delta)$ proves~\eqref{eq:fixedlead}.
\end{proof}

\subsection{When the phase converges}
\begin{proof}[Proof of Theorem~\ref{thm:fixed}]
Both $\mathcal L_n$ and $D(\delta)$ are positive, the latter by the alternating series test.
If $b=0$, equivalently if~\eqref{eq:tenths} holds, the leading coefficient in~\eqref{eq:fixedlead} never vanishes.
Then
\begin{equation}
 \widehat Q_n=\e^{dV/(2\pi)+3\pi\ii p/4}\frac{\mathcal L_{n+1}}{\mathcal L_n}(1+o(1))\,.
\end{equation}
The fourth power of the unit phase tends to $-1$.
For odd and even $n$, respectively, $\mathcal L_n$ equals $\mathcal J(\delta)$ and $\mathcal J(1-\delta)$, where
\begin{equation}
 \mathcal J(x)=\sum_{j\ge0}\left((2j+x)^{-s}+(2j+2-x)^{-s}\right)\,.
\end{equation}
Each pair is strictly decreasing for $0<x<1$, as is seen by differentiation.
Thus the two values agree precisely at $\delta=1/2$, proving the assertion about the complex ratio when $b=0$.

Suppose $b\ne0$.
We use only the odd colors to avoid any possible cancellation on the even classes.
For odd $n$ the real number $t=b/\mathcal L_n$ is constant and
\begin{equation}
 0<|t|<2\left(\frac{2\delta}{1+2\delta}\right)^s\le\frac89\,,
\end{equation}
since $\mathcal L_n\ge\delta^{-s}$ and $D(\delta)<(1+2\delta)^{-s}$.
In particular the leading term is nonzero on every odd class.
By~\eqref{eq:fixedlead}, $|\widehat W_n|$ grows exponentially along odd colors, which excludes $\widehat Q_n\to0$.

As $n$ advances by two, $\xi=\e^{\ii\psi_n}$ rotates by $\ii$ or $-\ii$.
If the consecutive phase converged, multiplying two consecutive quotients in~\eqref{eq:branch} would force the four values $f(\xi)=\ph(t+\xi)^4$ to form a geometric cycle with step $v$, where $v^4=1$.
In particular,
\begin{equation}
 v^2=\frac{f(-\xi)}{f(\xi)}
 =\ph\!\left(1-t^2+2\ii t\operatorname{Im}\xi\right)^4\,.
\end{equation}
The real part inside $\ph$ is positive.
The value $v^2=1$ would force all four directions to be real.
For $v^2=-1$ we need $2|t\operatorname{Im}\xi|=1-t^2$ for every direction.
Hence $|\operatorname{Re}\xi|=|\operatorname{Im}\xi|=1/\sqrt2$ and $t^2=2-\sqrt3$.
Taking $\xi=\e^{\ii\pi/4}$ gives
\begin{equation}
 \frac{f(\ii\xi)}{f(\xi)}
 =\ph\!\left((t+\ii\xi)\overline{(t+\xi)}\right)^4
 =\ph(t^2+\ii)^4=\e^{5\pi\ii/3}\,.
\end{equation}
This contradicts $f(\ii\xi)/f(\xi)\in\{v,v^{-1}\}=\{\ii,-\ii\}$.
The phase therefore fails to converge, which also excludes a nonzero limit of the complex ratio.
\end{proof}

\section{Examples and finite-color tests}\label{sec:examples}

\subsection{Winding two and winding three}
For this section put $\lambda=1$ unless indicated otherwise and $K_w=L_{1,w,2}$.

\begin{corollary}\label{cor:parity}
For every fixed real $\lambda\ne0$, the winding-two cable $K_2$ satisfies
\begin{equation}
 \frac{|J_n(K_2;q_n(\lambda))|}{|J_n(E;q_n(\lambda))|^2}\sim
 \begin{cases}
 n/|\lambda| & n\ \text{even}\,,\\
 4-\pi & n\ \text{odd}\,.
 \end{cases}
 \label{eq:parity}
\end{equation}
\end{corollary}
\begin{proof}
For even $M$, the interior contributions cancel in~\eqref{eq:even}, leaving $-4[L_1(1)-1]=4-\pi$.
For odd $M$, the unique zero offset has $|a_*|=1$.
By~\eqref{eq:normalize} and~\eqref{eq:unit}, $|W_n|/T^2$ is asymptotic to $(4-\pi)|\lambda h|^2$ for even $M$ and to $|\lambda h|$ for odd $M$.
Divide by the square of~\eqref{eq:figure} and use $M=n+1$.
\end{proof}

Adding one more summand changes the phase conclusion.
For $L_{1,2,3}$ and even $M$, the constant in~\eqref{eq:oddconstant} is
\begin{equation}
 C_0=8(1-G)+\frac{\pi^2}{4}\,\ii^{1-M/2}\,.
 \label{eq:catalan}
\end{equation}
Indeed, $A_w=8$, $A_1=A_{-1}=\ii^{1-M/2}$, and $L_2(1)=L_2(3)=\pi^2/8$.
At $M\equiv0\pmod8$ the two adjacent phase ratios in~\eqref{eq:branch} tend to $-\ph(C_0)^4$ and $-\ph(C_0)^{-4}$.

For $w=3$, set $\chi_3=\pi/(2\sqrt3)$.
Then $L_1(1)=\chi_3$, $L_1(3)=0$, and $L_1(5)=-\chi_3$ by~\eqref{eq:cot}.
At $M\equiv0\pmod{12}$ the four interior terms give $-5\chi_3$.
At $M\equiv4\pmod{12}$ the surviving interior weights are $1$ and $4$ and both multiply $-\chi_3$.
The end contribution is $9(\chi_3-1)$ in both cases.
Hence the starting coefficient is the same signed number $4\chi_3-9$ on both classes.
For the next color the zero offsets have $a_*=-2$ and $2$, respectively.
Restoring the framing gives $\Omega_{M+1}/\Omega_M\to\ii$, so in the order just specified,
\begin{equation}
 \ph(W_{n+1}/W_n)\longrightarrow
 \e^{-5\pi\ii/6}
 \qquad\text{and}\qquad
 \e^{5\pi\ii/6}\,.
\end{equation}
Their fourth powers are the two nontrivial cube roots of unity in~\eqref{eq:branch}.

There is also a class with $(M,6)=3$.
For $M\equiv3\pmod{12}$, substitution in~\eqref{eq:even} gives $C=4\chi_3/3-\ii(9-8\chi_3)$.
At $M\equiv9\pmod{12}$ the value is its complex conjugate.
Both have modulus approximately $2.122852$.

\subsection{The linear correction for two summands}
The absolute error in~\eqref{eq:aggregate} for $s=1$ is of the same order as the first correction.
We retain signs in the sum to compute that correction.

\begin{proposition}\label{prop:two}
For $d=2$, $(M,H)>1$, and fixed $\lambda\ne0$, on each class modulo $4w$,
\begin{align}
 B_M&=C+hC^{(2)}_1+o(h)\,,\notag\\
 C^{(2)}_1
 &=\sint A_a\big[\ii\pi\beta\lambda(a^2-w^2)L_1(r_a)-a\lambda L_2(r_a)\big]
       +A_w[-w\lambda D_2-z]\,.
 \label{eq:two}
\end{align}
\end{proposition}

\begin{proof}
Set $t=r+a\lambda h$ and $\sinc(t)=\sin(\pi t)/(\pi t)$ with value one at zero.
In the first window let $\mathcal H(t)$ be the sum of $S_\ell^2/T$ times the exponential of the two exact sums on the right of~\eqref{eq:taylor}, with $x=t$.
Thus the first window contributes $\sinc(t)\mathcal H(t)$ to the companion ratio.
The function $\mathcal H$ is even and analytic on $|t|\le3K_M$.
Indeed, $\phi$ has an analytic logarithm representation on the unit disk, and $|t|<\ell$ keeps the logarithms in the tail analytic there.
Put
\begin{equation}
 \Delta_h(t)=\sinc(t/R)\exp(\ii\pi\beta t^2/R-zht^2)\mathcal H(t)^2-1\,.
\end{equation}
The bounds in~\eqref{eq:taylor} and the moment estimates of Proposition~\ref{prop:local} apply with $|t|$ in the remainders.
More explicitly, after extracting $\exp(-\pi\sqrt3\,t^2/R)$ from $\mathcal H(t)$ the remaining factor differs from one by
$O(|t|^2/M^2+|t|^4/M^3)+O_{\alpha_0}(M^{-\alpha_0})$.
The centered exponent is uniformly $o(1)$ in modulus on the disk, so the same second-order estimate for its exponential applies.
Since $1/R-h=O(h^3)$, it follows that
\begin{equation}
 \sup_{|t|\le3K_M}|\Delta_h(t)|\ll h\log^4 M\,,\qquad \Delta_h(0)=O_{\alpha_0}(M^{-\alpha_0})\,.
\end{equation}
Cauchy's estimate on $|t|\le2K_M$ gives $|\Delta_h'(t)|\ll\epsilon$, where $\epsilon=h^{3/2}\log^3 M$.

For $|r|\le K_M$, discard the superpolynomially small additive remainder of~\eqref{eq:local}.
The identity $m^2/R=a^2M+2ar+\lambda a^2h+t^2/R$ then gives the inner summand of~\eqref{eq:master} as
$\e^{zht^2}(1+\Delta_h(t))/t$, up to a factor $\sinc(a\lambda h)^2=1+O(h^2)$ and the later blocks of relative size $O(h^2)$.
These last errors cost $O(h^2\log M)$ in absolute sum.
For real $1/2\le |t|\le2K_M$, the odd function $\Psi(t)=\e^{zht^2}\Delta_h(t)/t$ satisfies
\begin{equation}
 |\Psi(t)|\ll\epsilon\,,\qquad |\Psi'(t)|\ll\epsilon/|t|\,,
\end{equation}
by the derivative estimate and Gaussian decay.
Pair $b+Hj$ with $b-Hj$ for a bounded representative $b$ on each interior lattice, and pair $1+Hj$ with $1-Hj$ across the equally weighted ends.
After reflection the arguments differ by $O(1)$, so the mean value bound costs $O(\epsilon/j)$ per pair for large $j$.
There are only boundedly many unpaired terms at the cutoffs and near zero.
Thus the signed error is $O(\epsilon\log M)=o(h)$.
Replacing $t^2$ in the remaining Gaussian by $r^2$ costs $O(h^2\sum_r\e^{-\sigma h r^2})=O(h^{3/2})$ for some $\sigma>0$.

We can now expand the denominator as in Lemma~\ref{lem:linear}.
The end correction from that expansion is $-w\lambda D_2$ before multiplication by $A_w$.
On a complete lattice the derivative of the damped $1/r$ sum is $z\sum_{r\equiv b\ (H)}r\e^{zh r^2}$.
Poisson summation bounds it by $O(h^{-3/2}\e^{-\sigma'/h})$ for some $\sigma'>0$.
Indeed, the zero Fourier mode vanishes and the others are bounded by a constant times $h^{-3/2}|k|\exp(\pi^2 k^2\operatorname{Re}(1/z)/(H^2h))$ at frequencies $k/H$.
The missing term at $r=1$ therefore supplies the entire derivative $-z$ at the ends.
Expanding the outer phase gives~\eqref{eq:two}.
\end{proof}

For $\lambda=1$ and $d=2$, fix a class with $(M,H)>1$ and define $X_M=M^2|W_{M-1}|/T_M^2$.
Since $R\sin(\pi n/R)/\pi=1-h+O(h^2)$, Proposition~\ref{prop:two} yields
\begin{equation}
 X_M=|C|+\frac{\gamma}{M}+o(M^{-1})\,,\qquad
 \gamma=|C|+\frac{\operatorname{Re}(C^{(2)}_1\overline C)}{|C|}\,.
 \label{eq:corrected}
\end{equation}
For $K_2$ with $M\equiv0\pmod4$, the interior correction is purely imaginary and
$\gamma=12-8\pi\sqrt3-8G-\pi\simeq-42.000502$.
For $K_3$ with $M\equiv3\pmod{12}$, we obtain $\gamma\simeq-71.657591$.

\subsection{Numerical checks}
We evaluated the signed sum~\eqref{eq:generic} with the full framing factor and no restriction to the asymptotic windows.
Set $\theta_n=\Theta_n/\pi^2\bmod1$ and let $b$ be a multiple of $24$.
Table~\ref{tab:phase} compares two odd starting colors for $K_3$ with two consecutive starting colors for the winding-two cables.
The first two phase columns use $M\equiv0,4\pmod{12}$, or $n\equiv11,3\pmod{12}$ as in~\eqref{eq:phase}.
Each remaining pair uses $M\equiv7,0\pmod8$.
The limits in the last two columns follow from~\eqref{eq:catalan}.

\begin{table}[htbp]
\caption{Consecutive phases in units of $\pi^2$ at $\lambda=1$.}
\label{tab:phase}
\centering
\renewcommand{\arraystretch}{1.12}
\begin{tabular}{@{}rrrrrrr@{}}
\toprule
 &\multicolumn{2}{c}{$L_{1,3,2}$}&\multicolumn{2}{c}{$L_{1,2,2}$}&\multicolumn{2}{c}{$L_{1,2,3}$}\\
\cmidrule(lr){2-3}\cmidrule(lr){4-5}\cmidrule(l){6-7}
$M\bmod 4w$ & $0$ & $4$ & $7$ & $0$ & $7$ & $0$\\
$b$ & $\theta_{b-1}$ & $\theta_{b+3}$ & $\theta_{b-2}$ & $\theta_{b-1}$ & $\theta_{b-2}$ & $\theta_{b-1}$\\
\midrule
120  & 0.319604 & 0.667070 & 0.564524 & 0.435500 & 0.419610 & 0.580657\\
480  & 0.329888 & 0.666046 & 0.511935 & 0.488062 & 0.344300 & 0.655718\\
1920 & 0.332487 & 0.666473 & 0.502802 & 0.497198 & 0.328902 & 0.671099\\
\midrule
Limit & $1/3$ & $2/3$ & $1/2$ & $1/2$ & 0.330655 & 0.669345\\
\bottomrule
\end{tabular}
\end{table}

Table~\ref{tab:coeff} tests the first corrections in~\eqref{eq:corrected} and~\eqref{eq:odd}.
For odd $d$ the prediction is $|C_0+C_{1/2}/\sqrt M+C_1/M|$.
The square-root term is present for $d=3$.
The last two rows test a negative meridional coefficient and a negative shift.

\begin{table}[htbp]
\caption{Finite sums and the predicted amplitudes through order $M^{-1}$.}
\label{tab:coeff}
\centering
\renewcommand{\arraystretch}{1.12}
\begin{tabular}{@{}ccrrrr@{}}
\toprule
$(p,w,d,\lambda)$ & Quantity & $M$ & Direct & Limit & Corrected\\
\midrule
$(1,2,2,1)$ & $X_M$ & 480 & 0.770998 & 0.858407 & 0.770906\\
 & & 1920 & 0.836534 & 0.858407 & 0.836532\\
$(1,3,2,1)$ & $X_M$ & 483 & 1.976122 & 2.122852 & 1.974492\\
 & & 1923 & 2.085669 & 2.122852 & 2.085588\\
$(1,2,3,1)$ & $|B_M|$ & 480 & 2.214580 & 2.557347 & 2.214479\\
 & & 1920 & 2.392140 & 2.557347 & 2.392172\\
$(-1,2,5,-2)$ & $|B_M|$ & 480 & 1.918363 & 2.059962 & 1.901813\\
 & & 1920 & 2.021320 & 2.059962 & 2.019222\\
\bottomrule
\end{tabular}
\end{table}

Table~\ref{tab:one} tests a single companion by direct evaluation of the entire cabling sum.
The leading and corrected columns are $|\sqrt M\,u_M|$ and $|\sqrt M\,u_M+v_M|$ from~\eqref{eq:uv}.
Write $Q^{(0)}_M$ for the leading factor in~\eqref{eq:rate}, and $\epsilon_M=|Q_n/Q^{(0)}_M-1|$.
For $(p,w)=(1,2)$ and $(2,3)$, $Q^{(0)}_M=Q_\infty$ and the limiting phases in units of $\pi^2$ are $1/2$ and $1/3$, respectively.
Even at $M=1920$ the relative error for $(1,2)$ is about $11\%$.
For $(4,3)$ the phase tends to $2/3$ while the modulus of $Q^{(0)}_M/\e^{V/(2\pi)}$ alternates between $1/3$ and $3$.
The corresponding observed values in the last two rows are $0.364433$ and $2.803504$.

\begin{table}[htbp]
\caption{Direct tests at $d=1$ and $\lambda=1$, with $n=M-1$.}
\label{tab:one}
\centering
\renewcommand{\arraystretch}{1.12}
\begin{tabular}{@{}crrrrrr@{}}
\toprule
$(p,w)$ & $M$ & $\theta_n$ & $|B_M|$ & Leading & Corrected & $\epsilon_M$\\
\midrule
$(1,2)$ & 120 & 0.739556 & 4.211562 & 4.140393 & 4.189254 & 0.372961\\
 & 480 & 0.634249 & 8.281675 & 8.280787 & 8.269547 & 0.214855\\
 & 1920 & 0.568020 & 16.524792 & 16.561573 & 16.520099 & 0.110713\\
\addlinespace
$(2,3)$ & 120 & 0.419341 & 7.210448 & 7.143193 & 7.118226 & 0.154326\\
 & 480 & 0.398809 & 14.256329 & 14.286386 & 14.226338 & 0.111581\\
 & 1920 & 0.368106 & 28.505687 & 28.572771 & 28.495246 & 0.059451\\
\addlinespace
$(4,3)$ & 1920 & 0.668399 & 28.038108 & 27.854890 & 28.054802 & 0.093343\\
 & 1921 & 0.629000 & 10.215365 & 9.287381 & 10.235604 & 0.086952\\
\bottomrule
\end{tabular}
\end{table}

\begin{samepage}
Finally, take $L_{1,2,3}$ and the same two starting colors $n=1918,1919$ as in the last two columns of Table~\ref{tab:phase}.
At $\delta=3/10$ we find $\widehat\Theta_n/\pi^2$ modulo one equal to $0.499361$ and $0.500637$, approaching the common limit $1/2$.
At $\delta=1/4$ the values are $0.305789$ and $0.240012$.
On these two classes modulo eight,~\eqref{eq:fixedlead} gives distinct limits $0.319404$ and $0.252530$.

\end{samepage}

\subsection*{Code.}
The ancillary file \texttt{anc/README.md} gives the commands to reproduce the computations, including the bounds in~\eqref{eq:finitebounds}.
The scripts \texttt{check.py} and \texttt{coefficients.py} evaluate~\eqref{eq:habirogeneric} by sine products and a backward recurrence, respectively.
The script \texttt{comparisons.py} uses the latter recurrence for Table~\ref{tab:one} and the fixed displacements.
Runs at two precisions agree to the digits shown.
For $d=1$, the script \texttt{phase\_check.py} compares the unpaired sum of weights with the identities in Section~\ref{sec:one}.
Among the $796$ coprime pairs with $2\le w\le25$ and $-2w<p<2w$, the eight cases with a constant limiting phase are exactly those in~\eqref{eq:classification}.

\subsection*{AI usage.}
I used ChatGPT (OpenAI) to develop and check mathematical arguments, search the literature, write and execute numerical verification scripts, and draft and revise the manuscript.
I used Claude (Anthropic) and Gemini (Google) to referee the paper internally.
I take full responsibility for the results and their presentation.

\section*{Acknowledgments}
I am grateful to Jim Halverson for drawing my attention to Hang's counterexamples to the Murakami--Murakami volume conjecture for arbitrary knots.
I thank Pratik Roy for sharing a draft of his paper with me before its arXiv announcement.
VJ is supported by the South African Research Chairs Initiative of the Department of Science, Technology, and Innovation and the National Research Foundation (grant 78554).

\bibliographystyle{JHEP}
\bibliography{Volume_phase_revised}
\end{document}